\documentclass[11pt,reqno]{amsart}

\usepackage{amsfonts, amsthm, amsmath}
\allowdisplaybreaks[4]

\usepackage{rotating}

\usepackage{tikz}

\usepackage{graphics}

\usepackage{amssymb}

\usepackage{amscd}

\usepackage[latin2]{inputenc}

\usepackage{t1enc}

\usepackage[mathscr]{eucal}

\usepackage{indentfirst}

\usepackage{graphicx}

\usepackage{graphics}

\usepackage{pict2e}

\usepackage{mathrsfs}

\usepackage{enumerate}
\usepackage{ferrers} 
\usepackage[pagebackref]{hyperref}
\hypersetup{colorlinks=true}
\usepackage{cite}
\usepackage{color}
\usepackage{epic}
\usepackage{hyperref} 
\usepackage{framed}
\usepackage{mathabx}

\numberwithin{equation}{section}
\theoremstyle{plain}

\newtheorem{theorem}{Theorem}[section]

\newtheorem{lemma}[theorem]{Lemma}

\newtheorem{corollary}[theorem]{Corollary}

\newtheorem{proposition}[theorem]{Proposition}

\theoremstyle{definition}

\newtheorem{Def}[theorem]{Definition}

\newtheorem{example}[theorem]{Example}

\newtheorem{remark}[theorem]{Remark}

\newtheorem{?}[theorem]{Problem}

\newtheoremstyle{named}{}{}{\itshape}{}{\bfseries}{.}{.5em}{#1\thmnote{ #3}}
\theoremstyle{named}

\newcommand{\f}[1]{\ifthenelse{\equal{#1}{1}}{(q;q)_\infty}{(q^{#1};q^{#1})_{\infty}}}

\def\cD{\mathcal{D}}
\def\cP{\mathcal{P}}
\def\cA{\mathcal{A}}
\def\cB{\mathcal{B}}
\def\cC{\mathcal{C}}
\def\cO{\mathcal{O}}
\def\cE{\mathcal{E}}
\def\cG{\mathcal{G}}
\def\cR{\mathcal{R}}
\def\tR{\tilde{\mathcal{R}}}
\def\Roe{\mathcal{R}^{\mathrm{oe}}}
\def\cT{\mathcal{T}}
\def\cS{\mathcal{S}}

\def\bN{\mathbb{N}}
\def\la{\lambda}
\def\ep{\epsilon}
\def\wf{\tilde{f}}
\def\sol{\mathrm{sol}}

\def\ga{\gamma}
\def\wt{\mathrm{wt}}

\def\tso{\mathrm{sol}_2}
\def\e{\mathrm{e}}
\def\o{\mathrm{o}}
\def\ots{\mathrm{osol_2}}
\def\ets{\mathrm{esol_2}}
\def\cF{\mathcal{F}}

\begin{document}
\title[SOL in strict partitions III: Rogers-Ramanujan partitions and multi-sum identities]{Sequences of odd length in strict partitions III: Rogers-Ramanujan partitions and multi-sum identities}

\author[S. Fu]{Shishuo Fu}
\address[Shishuo Fu]{College of Mathematics and Statistics \& Center for Discrete Mathematics, Chongqing University, Chongqing 401331, China}
\email{fsshuo@cqu.edu.cn}

\author[H. Li]{Haijun Li}
\address[Haijun Li]{College of Mathematics and Statistics, Chongqing University, Chongqing 401331, P.R. China}
\email{lihaijun@cqu.edu.cn}

\date{\today}

\begin{abstract}
In the first two papers of this series, we introduced and studied the statistic ``$\sol$'' on distinct partitions, which counts the number of sequences of odd length. In the present paper, applying the theory of base partitions, we generalize this statistic to partitions into parts differing by at least $d$ for any positive integer $d$, and we derive the corresponding bivariate generating function. When $d=2$, these partitions correspond to MacMahon's combinatorial interpretation of the sum side of the first Rogers-Ramanujan identity. Focusing on this case, we establish several double sum representations for the generating function, thereby providing partition-theoretic interpretations for a family of Rogers-Ramanujan type identities recently obtained by Wang et al. Furthermore, by refining the statistic according to the parity of the largest part in each sequence of odd length, we derive a new triple sum representation for Rogers-Ramanujan partitions. Specializing this result yields the sum sides of two additional Rogers-Ramanujan type identities discovered by Wang in his study of Nahm's problem.

\end{abstract}

\keywords{Integer partition, base partition, bijective combinatorics, Ferrers graph, Rogers-Ramanujan type identity.
\newline \indent 2020 {\it Mathematics Subject Classification}. 11P84, 05A17, 05A19.}

\maketitle

\section{Introduction}\label{sec:intro}

A {\it partition} $\la$ of a positive integer $n$ is defined as a non-decreasing sequence\footnote{This is contrary to the usual convention of listing the parts in non-increasing order, but is more convenient for our purpose.} of positive integers $(\la_1, \la_2, ..., \la_{\ell})$ such that $\la_1+\la_2+\cdots +\la_{\ell}=n$. We usually denote this partition as $\la_1+\la_2+\cdots +\la_{\ell}$ and write $\la\vdash n$. The summands $\la_i$ are called the {\it parts} of $\la$, the number of parts of $\la$, denoted $\ell(\la)$, is called the {\it length} of $\la$, and the number being partitioned, denoted $|\la|=n$, is called the {\it weight (or size)} of $\la$. For more details about integer partitions see \cite{andtp}.

Here and throughout this paper, we always assume $|q|<1$ for convergence and use the following $q$-series notation\cite{GR90}:
\begin{align*}
(a; q)_0:=1,\quad (a; q)_n:=\prod_{k=0}^{n-1}(1-aq^k),\quad (a; q)_{\infty}:=\prod_{k=0}^{\infty}(1-aq^k),\\
(a_1, ..., a_m; q)_n:=(a_1; q)_n\cdots (a_m; q)_n,\quad n\in \bN\cup\{\infty\}.
\end{align*}
In his 1894 paper\cite{rog94}, L. J. Rogers discovered many sum-product $q$-series identities.  The two most famous identities among them are
\begin{equation}
\sum_{n\geq 0}\frac{q^{n^2}}{(q; q)_n}=\frac{1}{(q, q^4; q^5)_{\infty}},\quad \sum_{n\geq 0}\frac{q^{n^2+n}}{(q; q)_n}=\frac{1}{(q^2, q^3; q^5)_{\infty}}.\label{1}
\end{equation}
Ramanujan's rediscovery of the two identities attracted people's attention to Rogers' works. Interests in finding similar identities, which are usually referred to as Rogers-Ramanujan type identities, have lasted for more than one hundred years and are still continuing. 

In the first two papers of this series \cite{FL241} and \cite{FL242}, we studied some Rogers-Ramanujan type identities for strict partitions and defined a new partition statistic ``$\sol$'', which counts the number of sequences of odd length in strict partitions. For example, denote the set of strict partitions by $\cD$, given a partition $\la=1+2+3+5+6+9+10+11+15\in \cD$, then $\sol(\la)=3$ because there are three sequences of odd length: $\{1, 2, 3\}$, $\{9, 10, 11\}$ and $\{15\}$. Therefore, we established a trivariate generating function as follows:
\begin{equation}
\sum_{\la\in \cD}x^{\sol(\la)}y^{\ell(\la)}q^{|\la|}=\sum_{i, j\geq 0}\frac{x^{i}y^{i+2j}q^{i^2+2ij+2j^2+j}}{(q; q)_i(q^2; q^2)_j}.\label{2}
\end{equation}

For a positive integer $d$, let $\cR_d(n)$ be the set of partitions of $n$ into parts differing by at least $d$, and denote $\cR_d=\bigcup_{n\geq 0}\cR_d(n)$, where $\cR_d(0)$ is understood to contain only the empty partition. In particular, when $d=1$, we have $\cR_1=\cD$; when $d=2$, we know that $\cR_2=:\cR$ is generated by $\sum_{n\geq 0} q^{n^2}/(q; q)_n$, i.e., the sum side of the first Rogers-Ramanujan identity (see for instance \cite[p.~33]{mac18} and \cite{sch17}). From now on, we shall refer to $\cR_2=\cR$ as the set of \emph{Rogers-Ramanujan partitions}.  

The first main objective of this paper is to extend the partition statistic ``$\sol$'', originally defined on distinct partitions, to partitions in $\cR_d$ for every positive integer $d$. 

\begin{Def}
Given a partition $\la\in \cR_d$, a maximal string of parts in $\la$ whose adjacent parts differ by exactly $d$ is called a {\it $d$-sequence} of $\la$. We denote by $\sol_d(\la)$ the number of $d$-sequences of odd length in $\la$.
\end{Def} 

Clearly, ``$\sol_1$'' coincides with the statistic ``$\sol$'' on distinct partitions, as introduced in our previous work \cite[Definition~1.3]{FL241}. For an example with $d=2$, suppose $\la=1+4+6+8+11+13\in \cR$, there are two $2$-sequences with odd length: $\{1\}$ and $\{4, 6, 8\}$, thus $\sol_2(\la)=2$. The following double sum expression for the bivariate generating function is our first main result, which is obtained via the ``base and increments decomposition''; see \cite[Section 2]{FL241} for its genesis and more details.

\begin{theorem}\label{thm:1}
Let $x, y, q$ be complex numbers and $|q|<1$. Then we have
\begin{equation}
\sum_{\la\in \cR_d}x^{\sol_d(\la)}y^{\ell(\la)}q^{|\la|}=\sum_{i, j\geq 0}\frac{x^{i}y^{i+2j}q^{(d+1)i^2/2+2dij+2dj^2+(1-d)i/2+(2-d)j}}{(q; q)_i(q^2; q^2)_j}.\label{3}
\end{equation}
\end{theorem}

From  the case $d=2$ of Theorem \ref{thm:1}, by specializing the parameters $x=y=1$ and $x=1,~y=q$, we obtain respectively the following double sum representations for the two Rogers-Ramanujan identities \eqref{1}, which first appeared in Wang's work~\cite{wan24} on Nahm's problem.

\begin{corollary}[{c.f. \cite[Theorem 3.4]{wan24}}]\label{cor:sol2-RR}
We have
\begin{equation}
\sum_{i, j\geq 0}\frac{q^{3i^2/2+4ij+4j^2-i/2}}{(q; q)_i(q^2; q^2)_j}=\frac{1}{(q, q^4; q^5)_{\infty}},\quad \sum_{i, j\geq 0}\frac{q^{3i^2/2+4ij+4j^2+i/2+2j}}{(q; q)_i(q^2; q^2)_j}=\frac{1}{(q^2, q^3; q^5)_{\infty}}.\label{4}
\end{equation}
\end{corollary}

Next, we focus our attention on the case $d=2$ and present several double and triple sum representations for Rogers-Ramanujan partitions. First, if we classify the parts in a partition $\la\in\cR$ by parity and let $\e(\la)$ and $\o(\la)$ denote the number of even and odd parts in $\la$, respectively, then we obtain a new double sum representation for $\cR$.

\begin{theorem}\label{thm:2}
Let $x, y, q$ be complex numbers and $|q|<1$. Then we have
\begin{equation}
\sum_{\la\in \cR}x^{\o(\la)}y^{\e(\la)}q^{|\la|}=\sum_{i, j\geq 0}\frac{x^{i}y^{j}q^{i^2+j^2+2ij+j}}{(q^2; q^2)_i(q^2; q^2)_j}.\label{5}
\end{equation}
\end{theorem}

Similarly, specializing $x=y=1$ and $x=y=q$ yields respectively two double sum identities for $\cR$ and
\[
    \tR:=\{\la\in\cR: \la_i\neq 1 \text{ for all $i$ }\},
\]
which first appeared in Li and Wang's work~\cite{LW24}.

\begin{corollary}[{c.f. \cite[Theorem 3.2]{LW24}}]
We have
\begin{equation}
\sum_{i, j\geq 0}\frac{q^{i^2+j^2+2ij+j}}{(q^2; q^2)_i(q^2; q^2)_j}=\frac{1}{(q, q^4; q^5)_{\infty}},\quad \sum_{i, j\geq 0}\frac{q^{i^2+j^2+2ij+2i+j}}{(q^2; q^2)_i(q^2; q^2)_j}=\frac{1}{(q^2, q^3; q^5)_{\infty}}.\label{6}
\end{equation}
\end{corollary}

In 2022, El Bachraoui found some new $q$-series identities through an extended Bailey transform\cite{bac22}. One of his main results is rephrased as follows.

\begin{theorem}[{c.f. \cite[Theorem 6]{bac22}}]\label{thm:3}
Let $x, y, q$ be complex numbers and $|q|<1$. There holds
\begin{equation}
(yq^2; q^2)_{\infty}\sum_{n\geq 0}\frac{(-y/x; q^2)_nx^nq^{\binom{n+1}{2}}}{(q; q)_n(yq^2; q^2)_n}=(-xq^2; q^2)_{\infty}\sum_{n\geq 0}\frac{x^nq^{n^2}(-y/x; q^2)_{n}}{(q^2; q^2)_n}.\label{7}
\end{equation}
\end{theorem}

We will provide a combinatorial proof of identity \eqref{7} via an involution on certain partition pairs. The key ingredient is a notion called ``L-shape'' that has been introduced in the first paper \cite{FL241} of this series. 
As a quick application, we obtain from \eqref{7} an identity that reduces a signed double sum to a single sum, as well as its companion identity that follows from a similarly constructed involution.

\begin{corollary}\label{thm:4}
Let $y, q$ be complex numbers and $|q|<1$. Then we have
\begin{equation}
\sum_{i, j\geq 0}\frac{(-1)^jy^{i+j}q^{3i^2/2+j^2+2ij-i/2+j}}{(q; q)_i(q^2; q^2)_j}
=\sum_{n\geq 0}\frac{y^nq^{2n^2-n}}{(q^2; q^2)_n}.\label{8}
\end{equation}
\end{corollary}

\begin{theorem}\label{thm:5}
Let $y, q$ be complex numbers and $|q|<1$. Then we have
\begin{equation}
\sum_{i, j\geq 0}\frac{(-1)^jy^{i+j}q^{3i^2/2+j^2+2ij-i/2}}{(q; q)_i(q^2; q^2)_j}
=\sum_{n\geq 0}\frac{y^nq^{2n^2}}{(q^2; q^2)_n}.\label{9}
\end{equation}
\end{theorem}

By specializing $y$, we obtain the following Rogers-Ramanujan type identities, which also serve as double sum representations for Rogers-Ramanujan partitions. A proof was also provided by Li and Wang using integration\cite{LW24}.

\begin{corollary}[{c.f. \cite[Theorem 3.6]{LW24}}]\label{coro:four double sums}
We have
\begin{equation}
\sum_{i, j\geq 0}\frac{(-1)^jq^{3i^2/2+j^2+2ij-i/2}}{(q; q)_i(q^2; q^2)_j}=\frac{1}{(q^2, q^8; q^{10})_{\infty}},\label{10}
\end{equation}
\begin{equation}
\sum_{i, j\geq 0}\frac{(-1)^jq^{3i^2/2+j^2+2ij+i/2+2j}}{(q; q)_i(q^2; q^2)_j}=\frac{1}{(q^2, q^8; q^{10})_{\infty}},\label{11}
\end{equation}
\begin{equation}
\sum_{i, j\geq 0}\frac{(-1)^jq^{3i^2/2+j^2+2ij+3i/2+2j}}{(q; q)_i(q^2; q^2)_j}=\frac{1}{(q^4, q^6; q^{10})_{\infty}},\label{12}
\end{equation}
\begin{equation}
\sum_{i, j\geq 0}\frac{(-1)^jq^{3i^2/2+j^2+2ij+5i/2+4j}}{(q; q)_i(q^2; q^2)_j}=\frac{1}{(q^4, q^6; q^{10})_{\infty}}.\label{13}
\end{equation}
\end{corollary}

Let us now turn to some triple sum representations for Rogers-Ramanujan partitions. Firstly, we refine the counting of $2$-sequences of odd length according to the parity of their largest part, thereby rewarding us with more delicate information about the underlying structure. More precisely, for $\la\in \cR$, let $\ots(\la)$ (resp.~$\ets(\la)$) denote the number of $2$-sequences of odd length whose largest part is odd (resp.~even). It follows that $\tso(\la)=\ots(\la)+\ets(\la)$ for every $\la\in \cR$.

For example, consider the partition
\begin{align*}
\la=1+4+6+8+13+15+17+19+21+26+28+34\in\cR.
\end{align*}
A direct inspection shows that the $2$-sequences of odd length in $\la$ are
$$\{1\},~\{4, 6, 8\},~\{13, 15, 17, 19, 21\},~\{34\}.$$
Therefore we have $\tso(\la)=4$. Among these four sequences, those whose largest part is odd are $\{1\}$ and $\{13, 15, 17, 19, 21\}$, while those whose largest part is even are $\{4, 6, 8\}$ and $\{34\}$. Hence we obtain that $\ots(\la)=\ets(\la)=2$. Now that $\tso$ has been split as $\ots$ and $\ets$, we are naturally led to a triple sum representation for Rogers-Ramanujan partitions.

\begin{theorem}\label{thm:41}
Let $x, y, z, q$ be complex numbers and $|q|<1$. Then we have
\begin{equation}
\sum_{\la\in \cR}x^{\ell(\la)}y^{\ots(\la)}z^{\ets(\la)}q^{|\la|}=\sum_{i, j, k\geq 0}\frac{x^{2i+j+k}y^jz^kq^{4i^2+2j^2+2k^2+4ij+4ik+2jk-j}}{(q^2; q^2)_i(q^2; q^2)_j(q^2; q^2)_k}.\label{41}
\end{equation}
\end{theorem}

By specializing the parameters $x=y=z=1$, and $x=q,~y=z=1$, respectively, we obtain the following Rogers-Ramanujan type identities, which also appear in Wang's paper~\cite{wan24}.
\begin{corollary}[{c.f. \cite[Equations (4.74) and (4.76)]{wan24}}]
We have
\begin{equation}
\sum_{i, j, k\geq 0}\frac{q^{4i^2+2j^2+2k^2+4ij+4ik+2jk-j}}{(q^2; q^2)_i(q^2; q^2)_j(q^2; q^2)_k}=\frac{1}{(q, q^4; q^5)_{\infty}},
\end{equation}
\begin{equation}
\sum_{i, j, k\geq 0}\frac{q^{4i^2+2j^2+2k^2+4ij+4ik+2jk+2i+j}}{(q^2; q^2)_i(q^2; q^2)_j(q^2; q^2)_k}=\frac{1}{(q^2, q^3; q^5)_{\infty}}.
\end{equation}
\end{corollary}

Beyond the representations above, the theory of base partitions yields another triple-sum representation for Rogers--Ramanujan partitions. Specifically, applying Theorem~\ref{thm:1} with $d=2$ and $d=3$ gives the following identity.

\begin{theorem}\label{thm:43}
Let $x$ and $q$ be complex numbers and $|q|<1$. Then we have
\begin{align}\label{eq:triple-122}
\sum_{\la\in \cR}x^{\ell(\la)}q^{|\la|}=\sum_{i, j, k\geq 0}\frac{x^{i+2j+2k}q^{2i^2+6j^2+4k^2+6ij+4ik+8jk-i-j}}{(q; q)_i(q^2; q^2)_j(q^2; q^2)_k}
\end{align}
\end{theorem}

By specializing the parameter $x=1$ and $x=q$, respectively, we obtain the following two Rogers-Ramanujan type identities, which also appear in the paper by Wang and Wang \cite{WW25}.
\begin{corollary}[{c.f. \cite[Theorem 3.13]{WW25}}]
We have
\begin{align}
\sum_{i, j, k\geq 0}\frac{q^{2i^2+6j^2+4k^2+6ij+4ik+8jk-i-j}}{(q; q)_i(q^2; q^2)_j(q^2; q^2)_k}&=\frac{1}{(q, q^4; q^5)_{\infty}},\\
\sum_{i, j, k\geq 0}\frac{q^{2i^2+6j^2+4k^2+6ij+4ik+8jk+j+2k}}{(q; q)_i(q^2; q^2)_j(q^2; q^2)_k}&=\frac{1}{(q^2, q^3; q^5)_{\infty}}.
\end{align}
\end{corollary}

The remainder of this paper is organized as follows. In Section \ref{sec:2}, we give proofs of Theorems \ref{thm:1} and \ref{thm:2} relying on the theory of base partitions. In Section \ref{sec:3}, we provide combinatorial proofs of Theorems \ref{thm:3} and \ref{thm:5}. In Section \ref{sec:4}, we focus on triple sum representations and present combinatorial proofs of Theorems \ref{thm:41} and \ref{thm:43}. Finally, in Section \ref{sec:con}, we conclude with a discussion of future work.

\section{Proofs of Theorems \ref{thm:1} and \ref{thm:2}}\label{sec:2}

In this section, we will provide combinatorial proofs of Theorems \ref{thm:1} and \ref{thm:2} by employing the base partition and increments decomposition. Due to the similarity in the approach, we shall only elaborate on the proof of Theorem \ref{thm:1}, and discuss that of Theorem \ref{thm:2} in brief. Here by ``base partition'', we mean a partition satisfying certain prescribed conditions that is of the smallest possible weight. 

We begin by refining the set $\cR_d$ via a ``singleton--pair'' decomposition. Let $\la=\la_1+\cdots+\la_{\ell}$ be a partition in $\cR_d$. For $i=1,2,\ldots,\ell$, we call the part $\la_i$ a \emph{singleton} if $\la_{i+1}-\la_i>d$; while the two parts $\la_i,\la_{i+1}$ are called a \emph{pair} if $\la_{i+1}-\la_i=d$, and the next part to be examined is $\la_{i+2}$. Here we use the convention that $\la_{\ell+1}=\infty$. 

\begin{Def}
For integers $i,j\ge 0$, let $\cR_d(i,j)$ be the set of partitions in $\cR_d$ consisting of $i$ singletons and $j$ pairs.
\end{Def}
Once a partition $\la$ has been split into singletons and pairs, we mark each singleton using parentheses ``$(\ )$'' as $(\la_i)$, and each pair using square brackets ``$[\ ]$'' as $[\la_i,\la_{i+1}]$. So for instance, the partition considered in Section~\ref{sec:intro}, when viewed as a partition in $\cR_2$, can be rewritten as
\[
    \la = (1)+[4,6]+(8)+[13,15]+[17,19]+(21)+[26,28]+(34),
\]
and we see that it belongs to $\cR_2(4,4)$. It is readily seen from the definition that for every $\la\in\cR_d(i,j)$, we have
\begin{align*}
    \ell(\la)=i+2j,\text{ and } \sol_d(\la)=i.
\end{align*}
Conversely, any sequence of length $k$ in $\la$ is necessarily decomposed as $\lfloor k/2\rfloor$ pairs and $k-2\lfloor k/2\rfloor$ singletons. We record this observation as the following proposition.
\begin{proposition}\label{prop:R_d equiv}
The set $\cR_d(i,j)$ is also the set of partitions $\la\in\cR_d$ such that $\ell(\la)=i+2j$ and $\sol_d(\la)=i$.
\end{proposition}
For given integers $d\ge 1$ and $i,j\ge 0$, we let 
\begin{align*}
    \beta:=\beta_{d}(i,j):=&[1, d+1]+[2d+1, 3d+1]+ \cdots+[(2j-2)d+1, (2j-1)d+1]\\
    &+(2jd+1)+(2jd+d+2)+\cdots+ (2jd+id-d+i).
\end{align*}
Expressed in this way, it is evident that $\beta\in\cR_d(i,j)$ and
\begin{align}\label{weight of beta}
|\beta|=\frac{1+d}{2}i^2+2dij+2dj^2+\frac{1-d}{2}i+(2-d)j.
\end{align}

\begin{lemma}\label{lem:beta}
The partition $\beta:=\beta_d(i,j)$ as defined above is the unique base partition in $\cR_d(i,j)$.
\end{lemma}

\begin{proof}
For any partition $\la\in\cR_d(i,j)$, we need to show that $|\la|\ge |\beta|$, and $|\la|=|\beta|$ if and only if $\la=\beta$. There are mainly two cases.

If $\la$ also begins with $j$ pairs followed by $i$ singletons, then $|\la|\ge |\beta|$, with equality holding if and only if $\la=\beta$. This is because none of the parts of $\beta$ can be decreased while preserving their types (i.e., pair or singleton).

Otherwise there must exist a singleton that precedes a pair in $\la$, say
\begin{align}\label{si-pa}
\la =& \cdots+\la_a + (s) + [s+d+1, s+2d+1] + \la_b+\cdots,
\end{align}
where $\la_{b}\ge s+3d+1$ can be of any type, and either $\la_a\le s-d$ belongs to a pair, or $\la_a\le s-d-1$ is a singleton by itself.

We can then ``swap'' the singleton $(s)$ with the pair $[s+d+1,s+2d+1]$ to obtain
\begin{align}\label{pa-si}
\tilde{\la} :=& \cdots+\la_a + [s,s+d] + (s+2d) + \la_b+\cdots\in\cR_d(i,j),
\end{align}
which satisfies that $|\tilde{\la}|=|\la|-2$. If any singletons still precede pairs in $\tilde{\la}$, we can repeatedly apply this swap to decrease the weight further. Hence, in this case, $|\la|>|\tilde{\la}|\ge |\beta|$. 



\end{proof}


Let $\cP_m$ (resp.~$2\cP_m$) denote the set of partitions with at most $m$ parts (resp.~$m$ even parts). Alternatively, we can think of these partitions as having exactly $m$ parts by appending zeros as parts if needed. It is well known that (see for instance \cite[Theorem 1.1]{andtp})
\begin{align}
    \sum_{\la\in\cP_m}q^{|\la|} &= \frac{1}{(q;q)_m},\label{gf:Pm}\\
    \sum_{\la\in 2\cP_m}q^{|\la|} &= \frac{1}{(q^2;q^2)_m}.\label{gf:Em}
\end{align}
For base partition $\beta$ defined as above and $i,j\ge 0$, we introduce the set of partition triples
\[
    \cT_d(i,j):=\{(\beta,\mu,\eta): \mu\in\cP_i,~\eta\in 2\cP_j\},\quad \cT_d:=\bigcup_{i,j\ge 0}\cT_d(i,j),
\]
and let $|(\beta,\mu,\eta)|:=|\beta|+|\mu|+|\eta|$ be the weight of the triple.

\begin{proof}[Proof of Theorem~\ref{thm:1}]
The proof proceeds in two steps. First, combining \eqref{weight of beta}, \eqref{gf:Pm}, and \eqref{gf:Em}, we obtain the generating function of $\cT_d(i,j)$:
\begin{align}\label{gf:T}
    \sum_{(\beta,\mu,\eta)\in\cT_d(i,j)} q^{|(\beta,\mu,\eta)|}
    = \frac{q^{(d+1)i^2/2+2dij+2dj^2+(1-d)i/2+(2-d)j}}{(q;q)_i(q^2;q^2)_j},
\end{align}
which matches the coefficient of $x^iy^{i+2j}$ on the right-hand side of \eqref{3}. Second, in view of Proposition~\ref{prop:R_d equiv}, it suffices to construct a weight-preserving bijection
\begin{align*}
    \varphi:=\varphi_d: \cT_d(i,j) &\to \cR_d(i,j),\\
    (\beta,\mu,\eta) &\mapsto \la.
\end{align*}

\medskip
\noindent\textbf{From $\cT_d(i,j)$ to $\cR_d(i,j)$.}
Given a triple $(\beta,\mu,\eta)\in\cT_d(i,j)$, we construct $\la\in\cR_d(i,j)$ via a sequence of forward moves and adjustments. Write $\mu=\mu_1+\mu_2+\cdots+\mu_i$ and $\eta=\eta_1+\eta_2+\cdots+\eta_j$, padding with zero parts if necessary so that $0\le \mu_1\le \mu_2\le\cdots\le \mu_i$ and $0\le \eta_1\le \eta_2\le\cdots\le \eta_j$.

We begin with the \emph{forward moves on singletons}. For $s=1,2,\ldots,i$ in order, add the $s$-th largest part $\mu_{i+1-s}$ to the $s$-th largest singleton of $\beta$. Because $\mu$ is a partition (so $\mu_k \ge \mu_{k-1}$ for all $k$), the gap between consecutive singletons can only increase, ensuring that each singleton remains a singleton and the gap condition is preserved. Thus, after all forward moves on singletons, we obtain
\[
    \text{Pairs} + (2jd+1+\mu_1) + (2jd+d+2+\mu_2) + \cdots + (2jd+id-d+i+\mu_i),
\]
which still belongs to $\cR_d(i,j)$.

Next, we perform the \emph{forward moves on pairs}. For $s=1,2,\ldots,j$ in order, we move the $s$-th largest pair forward $\eta_{j+1-s}/2$ times, where each forward move adds $1$ to both parts of the pair. Consequently, the part $\eta_{j+1-s}$ contributes a net weight increase of $2\cdot(\eta_{j+1-s}/2)=\eta_{j+1-s}$, preserving the total weight. If a forward move causes a pair to ``bump into'' an existing singleton and violate the gap condition of $\cR_d$, we resolve the collision using the following rule. (Throughout, the pair or singleton being moved is typeset in boldface.)

\smallskip
\noindent\textbf{Rule 1.} (One forward move on a pair and its adjustment.)
\begin{align*}
    &(\text{parts}\le t-d) + \mathbf{[t, t+d]} + (t+2d) + (\text{parts}\ge t+3d+1) \\
    \xrightarrow{\text{forward move}}~
    &(\text{parts}\le t-d) + \mathbf{[t+1, t+d+1]} + (t+2d) + (\text{parts}\ge t+3d+1).
\end{align*}
If the part $t+2d$ is absent, no collision occurs and we either perform the next forward move or stop, depending on the corresponding part of $\eta$. Otherwise, the difference between $t+d+1$ and $t+2d$ is $d-1$, which violates the $\cR_d$-condition, so we apply the adjustment
\begin{align*}
    &(\text{parts}\le t-d) + \mathbf{[t+1, t+d+1]} + (t+2d) + (\text{parts}\ge t+3d+1) \\
    \xrightarrow{\text{adjustment}}~
    &(\text{parts}\le t-d) + (t) + \mathbf{[t+d+1, t+2d+1]} + (\text{parts}\ge t+3d+1).
\end{align*}
Notice that this adjustment preserves both the total weight and the $\cR_d$-condition (as well as the number of pairs and singletons). Moreover, because the $s$-th largest pair is moved forward at least as many times as the pair preceding it, two pairs can never collide with each other.

Let $\la:=\varphi(\beta,\mu,\eta)$ denote the unique partition resulting from applying all forward moves on singletons according to $\mu$ and on pairs according to $\eta$. By construction, $\la\in\cR_d$ and
\begin{equation}\label{weight and stats}
    |(\beta,\mu,\eta)|=|\la|, \qquad \ell(\la)=\ell(\beta)=i+2j, \qquad \sol_d(\la)=\sol_d(\beta)=i.
\end{equation}
Hence $\la\in\cR_d(i,j)$, and $\varphi$ is a well-defined, weight-preserving map.

\medskip
\noindent\textbf{From $\cR_d(i,j)$ to $\cT_d(i,j)$.}
To construct the inverse map $\varphi^{-1}$, let $\la\in\cR_d(i,j)$ consist of $i$ singletons and $j$ pairs. We reverse the procedure above by applying a sequence of backward moves and adjustments.

For $s=1,2,\ldots,j$ in order, move the $s$-th smallest pair backward until it reaches $[(2s-2)d+1,(2s-1)d+1]$, recording the number of backward moves performed as $\eta_s/2$ (so that the even number $\eta_s$ will be the $s$-th smallest part of $\eta$). Each backward move subtracts $1$ from both parts of the pair; if a collision occurs with a singleton to its left, we resolve it via the following rule.

\smallskip
\noindent\textbf{Rule 2.} (One backward move on a pair and its adjustment.)
\begin{align*}
    &(\text{parts}\le t-d) + (t) + \mathbf{[t+d+1, t+2d+1]} + (\text{parts}\ge t+3d+1) \\
    \xrightarrow{\text{backward move}}~
    &(\text{parts}\le t-d) + (t) + \mathbf{[t+d, t+2d]} + (\text{parts}\ge t+3d+1).
\end{align*}
If the part $t$ is absent, we simply continue with the next backward move. Otherwise, this configuration contradicts the gap condition separating pairs and singletons, so we apply the adjustment
\begin{align*}
    &(\text{parts}\le t-d) + (t) + \mathbf{[t+d, t+2d]} + (\text{parts}\ge t+3d+1) \\
    \xrightarrow{\text{adjustment}}~
    &(\text{parts}\le t-d) + \mathbf{[t, t+d]} + (t+2d) + (\text{parts}\ge t+3d+1).
\end{align*}
Clearly, Rule~2 is the exact inverse of Rule~1. By the same reasoning as for forward moves, these operations are well-defined, and the pairs cannot collide with one another. Repeating this process for each pair in the specified order yields a partition of the form
\[
    [1, d+1] + [2d+1, 3d+1] + \cdots + [(2j-2)d+1, (2j-1)d+1] + \text{Singletons},
\]
along with a partition $\eta=\eta_1+\eta_2+\cdots+\eta_j$ into even parts satisfying $0\le \eta_1\le \eta_2\le\cdots\le \eta_j$.

Finally, to reduce the remaining singletons to
\[
    (2jd+1) + (2jd+d+2) + \cdots + (2jd+id-d+i),
\]
we subtract $\mu_s$ from the $s$-th smallest singleton so that it equals $2jd+sd-d+s$, for each $s=1,2,\ldots,i$. This recovers the base partition $\beta$ together with a partition $\mu=\mu_1+\mu_2+\cdots+\mu_i$ satisfying $0\le \mu_1\le \mu_2\le\cdots\le \mu_i$. Thus $\varphi^{-1}(\la)=(\beta,\mu,\eta)$ is well-defined and inverts $\varphi$.

\medskip
\noindent\textbf{Conclusion.}
From the constructions above, $\varphi:\cT_d(i,j)\to\cR_d(i,j)$ is a weight-preserving bijection satisfying \eqref{weight and stats}. Summing over all $i,j\ge 0$ yields
\begin{equation}\label{15}
    \sum_{\la\in\cR_d} x^{\sol_d(\la)} y^{\ell(\la)} q^{|\la|}
    = \sum_{(\beta,\mu,\eta)\in\cT_d} x^{\sol_d(\beta)} y^{\ell(\beta)} q^{|(\beta,\mu,\eta)|},
\end{equation}
which, combined with \eqref{gf:T}, completes the proof.
\end{proof}

\begin{proof}[Proof of Corollary~\ref{cor:sol2-RR}]
Setting $d=2$ and $x=y=1$ in \eqref{3}, we get
\[
    \sum_{\la\in\cR}q^{|\la|}=\sum_{i, j\geq 0}\frac{q^{3i^2/2+4ij+4j^2-i/2}}{(q; q)_i(q^2; q^2)_j}.
\]
In view of the 1st Rogers-Ramanujan identity, this gives us the first identity in \eqref{4}.

On the other hand, recall that the series $\sum_{n\ge 0}q^{n^2+n}/(q;q)_n$ generates those partitions in $\tR$. By subtracting each part by $1$, every partition $\tilde{\la}\in\tR$ is in one-to-one correspondence with a Rogers-Ramanujan partition $\la\in\cR$, such that $|\tilde{\la}|=|\la|+\ell(\la)$. In terms of generating function, we should set the parameters to be $x=1$ and $y=q$ in \eqref{3}, yielding
\[
    \sum_{\tilde{\la}\in\tR}q^{|\tilde{\la}|}=\sum_{\la\in\cR}q^{\ell(\la)}\cdot q^{|\la|}=\sum_{i, j\geq 0}\frac{q^{3i^2/2+4ij+4j^2+i/2+2j}}{(q; q)_i(q^2; q^2)_j}.
\]
Combining this with the 2nd Rogers-Ramanujan identity, we obtain the second identity in \eqref{4}.
\end{proof}

\begin{example}
We provide an example with $d=2$ to present these operations step-by-step. For a given triple $\tau=(\beta, \mu, \eta)$ where
\begin{align*}
\beta=[1, 3]+ [5, 7]+(9)+(12),\quad \mu=1+1,\quad\eta=2+6,
\end{align*}
we obtain the unique $\la\in \cR$ by applying the above bijection $\varphi$.
\begin{align*}
\beta&\xrightarrow{\mu}[1, 3]+ [5, 7]+ (10)+ (13)\\
&\xrightarrow{\text{two forward moves}}[1, 3]+\mathbf{[7,9]}+(10)+(13)\\
&\xrightarrow{\text{an adjustment}}[1,3]+(6)+\mathbf{[9,11]}+(13)\\
&\xrightarrow{\text{one forward move}}[1,3]+(6)+\mathbf{[10,12]}+(13)\\
&\xrightarrow{\text{an adjustment}}[1,3]+(6)+(9)+\mathbf{[12,14]}\quad (\eta_2=6)\\
&\xrightarrow{\text{one forward move}}\mathbf{[2,4]}+(6)+(9)+[12,14]=\la=\varphi(\tau)\quad (\eta_1=2).
\end{align*}
Verify that $|\la|=|\beta|+|\mu|+|\eta|=47$, $\ell(\la)=\ell(\beta)=6$ and $\sol_2(\la)=\sol_2(\beta)=2$. We leave the inverse map for readers to verify.
\end{example}

For $i,j\ge 0$, let $\Roe(i,j)$ be the set of Rogers-Ramanujan partitions with $i$ odd parts and $j$ even parts. The base partition for $\Roe(i,j)$ is characterized as follows.
\begin{lemma}\label{lem:base for Roe}
For any integers $i,j\ge 0$, the unique base partition of the set $\Roe(i,j)$ is given by
\begin{align*}
\gamma=\gamma(i,j):=(1)+(3)+\cdots +(2i-1)+(2i+2)+(2i+4)+\cdots +(2i+2j).
\end{align*}
\end{lemma}
\begin{proof}
Take any partition $\la \in \Roe(i,j)$. If $\la$ also has $i$ odd parts preceding $j$ even parts, just as $\gamma$ does, then $|\la| \ge |\gamma|$, with equality holding if and only if $\la = \gamma$. Otherwise, we may assume that $k$ consecutive even parts precede an odd part, say
\[
    \la = \cdots + \la_a + (2m) + (2m+2) + \cdots + (2m+2k-2) + (2m+2k+1) + \la_b + \cdots,
\]
where $\la_b \ge 2m+2k+3$, and either $\la_a$ does not exist (i.e., $\la_1 = 2m$) or $\la_a \le 2m-3$. Analogously to the proof of Lemma~\ref{lem:beta}, we swap the string of $k$ even parts with the odd part $(2m+2k+1)$ to obtain
\[
    \tilde{\la} := \cdots + \la_a + (2m-1) + (2m+2) + \cdots + (2m+2k-2) + (2m+2k) + \la_b + \cdots.
\]
Clearly, $|\tilde{\la}| = |\la| - 2$. Should there be any other even parts preceding odd parts in $\tilde{\la}$, we can repeatedly apply the swap above to decrease the weight further. Hence $|\la| > |\tilde{\la}| \ge |\gamma|$, as desired.
\end{proof}

\begin{proof}[Proof of Theorem~\ref{thm:2}]
The proof proceeds similarly to that of Theorem~\ref{thm:1}, except that we use the new base partition $\gamma$ and adapt the transition rules accordingly. We introduce another set of triples:
\[
    \cS(i,j) := \{(\gamma, \mu, \eta) : \mu \in 2\cP_i,~\eta \in 2\cP_j\}.
\]
It is straightforward to compute that $|\gamma| = i^2 + j^2 + 2ij + j$, $\o(\gamma) = i$, and $\e(\gamma) = j$. Thus, the generating function for $\cS(i,j)$ is given by
\begin{equation}
\sum_{(\gamma, \mu, \eta) \in \cS(i,j)} x^{\o(\gamma)} y^{\e(\gamma)} q^{|\gamma|+|\mu|+|\eta|} = \frac{x^i y^j q^{i^2+j^2+2ij+j}}{(q^2; q^2)_i (q^2; q^2)_j}.\label{16}
\end{equation}

Next, we construct a bijection $\psi : \cS(i,j) \to \Roe(i,j)$ via forward and backward moves tailored to the current setting. More precisely, to map a triple $(\gamma, \mu, \eta)$ to a partition $\la$, we start with the base partition $\gamma$, use the parts of $\eta$ to move the $j$ even parts of $\gamma$ forward, and use the parts of $\mu$ to move the $i$ odd parts of $\gamma$ forward. A single forward move increases a part by $2$ while preserving its parity; since all parts of $\mu$ and $\eta$ are even, a part such as $\mu_k$ induces $\mu_k / 2$ forward moves. We replace the rules from the proof of Theorem~\ref{thm:1} with the following:

\noindent\textbf{RULE 3.} (Forward moves and adjustments)
\begin{align*}
&(\text{parts} \leq 2t-3) + \mathbf{(2t-1)} + (2t+2) + (\text{parts} \geq 2t+4)\\
\xrightarrow{\text{one forward move}}\;&(\text{parts} \leq 2t-3) + \mathbf{(2t+1)} + (2t+2) + (\text{parts} \geq 2t+4)\\
\xrightarrow{\text{an adjustment}}\;&(\text{parts} \leq 2t-3) + (2t) + \mathbf{(2t+3)} + (\text{parts} \geq 2t+4)
\end{align*}
Note that if the part $(2t+4)$ is present, we must continue applying adjustments until the gap condition is satisfied.

\noindent\textbf{RULE 4.} (Backward moves and adjustments)
\begin{align*}
&(\text{parts} \leq 2t-2) + (2t) + \mathbf{(2t+3)} + (\text{parts} \geq 2t+5)\\
\xrightarrow{\text{one backward move}}\;&(\text{parts} \leq 2t-2) + (2t) + \mathbf{(2t+1)} + (\text{parts} \geq 2t+5)\\
\xrightarrow{\text{an adjustment}}\;&(\text{parts} \leq 2t-2) + \mathbf{(2t-1)} + (2t+2) + (\text{parts} \geq 2t+5)
\end{align*}
Note that if the part $(2t-2)$ is present, we must continue applying adjustments until the gap condition is satisfied.

With the two rules above resolving all collisions, we obtain a bijection $\psi$ between $\cS(i,j)$ and $\Roe(i,j)$. Moreover, for a given $\tau = (\gamma, \mu, \eta) \in \cS(i,j)$ with $\psi(\tau) = \la \in \cR$, we have $\o(\la) = \o(\gamma)$, $\e(\la) = \e(\gamma)$, and $|\la| = |\gamma| + |\mu| + |\eta|$. Hence, we obtain
\begin{equation}
\sum_{\la \in \cR} x^{\o(\la)} y^{\e(\la)} q^{|\la|} = \sum_{i,j \ge 0} \sum_{(\gamma, \mu, \eta) \in \cS(i,j)} x^{\o(\gamma)} y^{\e(\gamma)} q^{|\gamma|+|\mu|+|\eta|}.\label{17}
\end{equation}
Combining \eqref{17} with \eqref{16} completes the proof.
\end{proof}

\begin{example}
Denote the empty partition by $\ep$. Table~\ref{tab:R16} lists all $17$ partitions $\la \in \cR(16)$ together with their corresponding partition triples: $(\beta, \mu, \eta) = \varphi^{-1}(\la)$ from Theorem~\ref{thm:1}, and $(\gamma, \mu, \eta) = \psi^{-1}(\la)$ from Theorem~\ref{thm:2}. The last three columns record the associated partition statistics $\tso(\la)$, $\o(\la)$, and $\e(\la)$. Note that we have dropped the parentheses for the singletons and zero parts in $\mu$'s and $\eta$'s.

\begin{table}[htbp]
  \centering
  \caption{The $17$ partitions in $\cR(16)$, their corresponding triples under $\varphi^{-1}$ and $\psi^{-1}$, and the associated statistics.}
  \label{tab:R16}
  \begin{tabular}{c|c|c|c|c|c}
    $\la \in \cR(16)$ & $(\beta, \mu, \eta)$ in Thm.~\ref{thm:1} & $(\gamma, \mu, \eta)$ in Thm.~\ref{thm:2} & $\tso(\la)$ & $\o(\la)$ & $\e(\la)$ \\
    \hline
    $16$      & $(1, 15, \ep)$              & $(2, \ep, 14)$          & $1$ & $0$ & $1$ \\
    $1+15$    & $(1+4, 11, \ep)$            & $(1+3, 12, \ep)$        & $2$ & $2$ & $0$ \\
    $2+14$    & $(1+4, 1+10, \ep)$          & $(2+4, \ep, 10)$        & $2$ & $0$ & $2$ \\
    $3+13$    & $(1+4, 2+9, \ep)$           & $(1+3, 2+10, \ep)$      & $2$ & $2$ & $0$ \\
    $4+12$    & $(1+4, 3+8, \ep)$           & $(2+4, \ep, 2+8)$       & $2$ & $0$ & $2$ \\
    $5+11$    & $(1+4, 4+7, \ep)$           & $(1+3, 4+8, \ep)$       & $2$ & $2$ & $0$ \\
    $6+10$    & $(1+4, 5+6, \ep)$           & $(2+4, \ep, 4+6)$       & $2$ & $0$ & $2$ \\
    $7+9$     & $([1+3], \ep, 12)$          & $(1+3, 6+6, \ep)$       & $0$ & $2$ & $0$ \\
    $1+3+12$  & $([1+3]+5, 7, \ep)$         & $(1+3+6, \ep, 6)$       & $1$ & $2$ & $1$ \\
    $1+4+11$  & $(1+4+7, 4, \ep)$           & $(1+3+6, 6, \ep)$       & $3$ & $2$ & $1$ \\
    $1+5+10$  & $(1+4+7, 1+3, \ep)$         & $(1+3+6, 2, 4)$         & $3$ & $2$ & $1$ \\
    $1+6+9$   & $(1+4+7, 2+2, \ep)$         & $(1+3+6, 4, 2)$         & $3$ & $2$ & $1$ \\
    $2+4+10$  & $([1+3]+5, 5, 2)$           & $(2+4+6, \ep, 4)$       & $1$ & $0$ & $3$ \\
    $2+5+9$   & $(1+4+7, 1+1+2, \ep)$       & $(1+3+6, 2+4, \ep)$     & $3$ & $2$ & $1$ \\
    $2+6+8$   & $([1+3]+5, 1, 6)$           & $(2+4+6, \ep, 2+2)$     & $1$ & $0$ & $3$ \\
    $3+5+8$   & $([1+3]+5, 3, 4)$           & $(1+3+6, 2+2, 2)$       & $1$ & $2$ & $1$ \\
    $1+3+5+7$ & $([1+3]+[5+7], \ep, \ep)$   & $(1+3+5+7, \ep, \ep)$   & $0$ & $4$ & $0$ \\
  \end{tabular}
\end{table}
\end{example}

\begin{remark}
In 2024, Lin, Lin, and Zhang~\cite{lin23} investigated the following identity of Ramanujan~\cite[Entry 1.5.1]{lostbk2} as well as its refinements:
\begin{equation}
\sum_{n\geq 0}\frac{a^nq^{n^2}}{(q; q)_n}=\sum_{n\geq 0}\frac{a^nq^{n^2}}{(q^2; q^2)_n}(-aq^{2n+2}; q^2)_{\infty}.\label{18}
\end{equation}
By Euler's identity \cite[Eq.~(2.2.6)]{andtp}, the product $(-aq^{2n+2};q^2)_{\infty}$ expands into a single sum. Consequently, setting $x = y = a$ in Theorem~\ref{thm:2} yields \eqref{18}.
\end{remark}

\section{Proofs of Theorems \ref{thm:3} and \ref{thm:5}}\label{sec:3}

We give a combinatorial proof of Theorem~\ref{thm:3} in three steps. First, we interpret both sides of \eqref{7} as the generating functions of two sets of partition pairs. Then, for the left-hand side, we construct a sign-reversing involution $f$ and characterize its fixed points. Finally, we show that there is a bijection $g$ linking the fixed points of $f$ and the partition pairs from the right-hand side of \eqref{7}. A similar construction leads to an involutive proof of Theorem~\ref{thm:5}.

Let us rewrite the left-hand side of \eqref{7} as
\begin{equation}
(yq^2; q^2)_{\infty}\sum_{n\geq 0}\frac{(-y/x; q^2)_nx^nq^{\binom{n+1}{2}}}{(q; q)_n(yq^2; q^2)_n}=\sum_{n\geq 0}\frac{(x+y)(x+yq^2)\cdots (x+yq^{2n-2})q^{\binom{n+1}{2}}}{(q; q)_n}(yq^{2n+2}; q^2)_{\infty},\label{32}
\end{equation}
whose summand has a partition-theoretic interpretation in terms of a weighted counting over the set $\cA_1(n)\times\cB_1(n)$ of partition pairs defined as follows.
\begin{itemize}
\item Let $\cA_1(n)$ be the set of partitions $\la$ into distinct parts satisfying that
\begin{enumerate}[(1)]
\item the number of parts $\ell(\la)=n$;
\item each part is labeled as $x$ or $y$, and if $\la_i$ is labeled as $y$, then $\la_{i+1}-\la_i\geq 3$;
\item by convention $\la_{n+1}=+\infty$, ensuring that $\la_n$ can be labeled as either $x$ or $y$.
\end{enumerate}

\item Let $\cB_1(n)$ be the set of partitions $\mu$ into distinct even parts satisfying that
\begin{enumerate}[(1)]
\item the smallest part $\mu_1 \geq 2n+2$ if $\mu\neq\ep$;
\item each part is labeled as $y$.
\end{enumerate}
\end{itemize}

Besides the usual size-weight $|(\la,\mu)|:=|\la|+|\mu|$, each pair $(\la,\mu)$ is assigned a signed weight $\wt(\la,\mu)$, which is $(-1)^{\ell(\mu)}$ multiplied by the labels of all parts in $\la$ and $\mu$. The following result is straightforward from the definition of $\cA_1(n)\times\cB_1(n)$, so we omit its proof.
\begin{proposition}
For every $n\ge 0$, we have
\begin{align}\label{gf:A times B}
\sum_{(\la,\mu)\in\cA_1(n)\times\cB_1(n)}\wt(\la,\mu)q^{|(\la,\mu)|} &= \frac{(x+y)(x+yq^2)\cdots (x+yq^{2n-2})q^{\binom{n+1}{2}}}{(q; q)_n}(yq^{2n+2}; q^2)_{\infty}.
\end{align}
\end{proposition}

The following notion is crucial for the construction of $f$. A similar concept of ``L-shape'' appeared in our earlier work~\cite[Definition 4.2]{FL241}.

\begin{Def}\label{def:2L-shape}
Suppose $\la=(\la_{1}, \la_{2}, \ldots, \la_{m})$ is a partition with $\la_{1}\leq\la_{2}\leq\cdots\leq\la_{m}$ and $\ell(\la)=m$. The \emph{$2$L-shape} at the part $\la_{k}$ ($1\leq k\leq m$) refers to the shaded region of its Ferrers graph as shown below. We denote the size of the $2$L-shape at $\la_{k}$ by $s_{k}:=\la_{k}+2(\ell(\la)-k)$.
\begin{ferrers}
        \addsketchrows{12+11+9+7+4+3+1}
        \addline{0.5}{0}{0.5}{-1.5}
        \addline{0}{-1.5}{3.5}{-1.5}
        \addline{0}{-1}{4.5}{-1}
        \highlightcellbycolor{1}{1}{black}
        \highlightcellbycolor{1}{2}{black}
        \highlightcellbycolor{2}{1}{black}
        \highlightcellbycolor{2}{2}{black}
        \highlightcellbycolor{3}{1}{black}
        \highlightcellbycolor{3}{2}{black}
        \highlightcellbycolor{3}{3}{black}
        \highlightcellbycolor{3}{4}{black}
        \highlightcellbycolor{3}{5}{black}
        \highlightcellbycolor{3}{6}{black}
        \highlightcellbycolor{3}{7}{black}
        \highlightcellbycolor{3}{8}{black}
        \highlightcellbycolor{3}{9}{black}
        \addtext{-0.75}{-0.25}{$\lambda_{m}\rightarrow$}
        \addtext{-1}{-0.75}{$\vdots$}
        \addtext{-0.75}{-1.25}{$\lambda_{k}\rightarrow$}
        \addtext{-1}{-2.25}{$\vdots$}
        \addtext{-0.75}{-3.25}{$\lambda_{1}\rightarrow$}
        \addtext{0.5}{0.3}{$\overbrace{}^{\text{2 cells}}$}
\end{ferrers}
\end{Def}

Let $\cA_1\times\cB_1:=\bigcup_{n\ge 0}\cA_1(n)\times\cB_1(n)$. We are going to construct a sign-reversing involution $f:\cA_1\times\cB_1\to \cA_1\times\cB_1$, resembling Franklin's celebrated involution for Euler's pentagonal number theorem. We associate with each pair $(\la,\mu)\in\cA_1\times\cB_1$ two values $a(\la)$ and $b(\mu)$, defined as follows.

\begin{Def}\label{def:active}
Given $\la=(\la_1,\ldots,\la_n)\in \cA_1(n)$ with $2$L-shape sizes $s_r=\la_r+2(n-r)$ for $1\le r\le n$, an index $k\in\{1,\ldots,n\}$ is called \emph{active} if
\begin{enumerate}[(1)]
\item $\la_k\ge 2k$, $\la_k$ is even, and $\la_k$ is labeled as $y$;
\item for every $1\le j<k$, we have $\la_j\le \la_k-2(k-j)$ (equivalently, $s_j\le s_k$).
\end{enumerate}
For any pair $(\la, \mu)\in \cA_1\times \cB_1$, let $a(\la):=s_k$, where $k$ is the smallest active index of $\la$, and set $a(\la):=+\infty$ if $\la$ has no active index; let $b(\mu):=\mu_1$, and set $b(\mu):=+\infty$ if $\mu=\ep$.
\end{Def}

For instance, the two values associated with the pair
\[
(\la,\mu)=(1_x+5_x+6_y+10_y+13_x+16_y,\, 14_y+18_y)\in\cA_1(6)\times\cB_1(6)
\]
are $a(\la)=14$ (from $k=4$, as $(s_1,\ldots,s_6)=(11,13,12,14,15,16)$) and $b(\mu)=14$. Let us introduce
\[
\cF:=\{(\la,\mu)\in\cA_1\times\cB_1:a(\la)=b(\mu)=+\infty\}.
\]
Equivalently, a pair $(\la,\mu)$ belongs to $\cF$ if and only if $\mu=\ep$ and $\la$ has no active index.

\begin{lemma}\label{lem:f and fixed pt}
There exists an involution $f:\cA_1\times\cB_1\to \cA_1\times\cB_1$ that has $\cF$ as its set of fixed points, and whenever $(\la',\mu'):=f(\la,\mu)\neq (\la,\mu)$, we have $|\la'|+|\mu'|=|\la|+|\mu|$ and
\begin{align}\label{f:sign change}
\wt(\la',\mu')=-\wt(\la,\mu).
\end{align}
Consequently, we have
\begin{align}\label{gf:A-B canceled}
\sum_{(\la,\mu)\in\cA_1\times\cB_1}\wt(\la,\mu)q^{|(\la,\mu)|} &=\sum_{(\la,\mu)\in\cF}\wt(\la,\mu)q^{|(\la,\mu)|}.
\end{align}
\end{lemma}

\begin{proof}
Let $f$ be the identity map on $\cF$. Take any $(\la,\mu)\in(\cA_1(n)\times\cB_1(n))\setminus\cF$, where $\la=(\la_1, \la_2, \ldots, \la_n)$ and $\mu=(\mu_1, \mu_2, \ldots)$. Note first that for any $\la\in\cA_1(n)$ and any $k\in\{1,\ldots,n\}$ such that $\la_k\ge 2k$ is even and labeled as $y$, deleting the $2$L-shape at $\la_k$ produces the labeled partition $\tilde{\la}=(\tilde{\la}_1,\ldots,\tilde{\la}_{n-1})$ given by $\tilde{\la}_r=\la_r$ for $r<k$ and $\tilde{\la}_r=\la_{r+1}-2$ for $k\le r\le n-1$ (preserving all labels). This always yields a valid partition $\tilde{\la}\in\cA_1(n-1)$: if $k\le n-1$, then $\la_{k+1}-\la_k\ge 3$ implies $\tilde{\la}_k=\la_{k+1}-2\ge \la_k+1\ge 3$, and for $k\ge 2$ we have $\tilde{\la}_k-\tilde{\la}_{k-1}\ge \la_k+1-\la_{k-1}\ge 2$ (and $\ge 4$ if $\la_{k-1}$ is labeled as $y$), while all other consecutive differences and labels are unchanged.

Conversely, for $\la\in\cA_1(n)$, an even integer $b\ge 2n+2$, and $i\in\{1,\ldots,n+1\}$, inserting a $y$-labeled $2$L-shape of size $b$ at position $i$ of $\la$ produces the labeled partition $\la'=(\la'_1,\ldots,\la'_{n+1})$ defined by $\la'_r=\la_r$ for $r<i$ (with the same label), $\la'_i=b-2(n+1-i)$ labeled as $y$, and $\la'_r=\la_{r-1}+2$ for $r>i$ (with the same label as $\la_{r-1}$). Clearly $\la'_i\ge 2i\ge 2$ is even, and the $2$L-shape sizes of $\la'$ are $s'_r=s_r+2$ for $r<i$, $s'_i=b$, and $s'_r=s_{r-1}+2$ for $r>i$. Furthermore, $\la'\in\cA_1(n+1)$ if and only if the following two boundary conditions hold:
\begin{itemize}
\item (left boundary, when $i>1$) $\la'_i-\la'_{i-1}=b-s_{i-1}\ge 1$ if $\la_{i-1}$ is labeled as $x$, and $\ge 3$ if $\la_{i-1}$ is labeled as $y$;
\item (right boundary, when $i\le n$) $\la'_{i+1}-\la'_i=s_i+4-b\ge 3$, i.e., $b\le s_i+1$.
\end{itemize}

Setting $s_{n+1}:=+\infty$, we define $f(\la,\mu)=(\la',\mu')$ according to the following two cases:

\noindent\textbf{CASE 1.} If $a(\la)\ge b(\mu)$, then $b:=b(\mu)=\mu_1\ge 2n+2$ is even.
\begin{enumerate}[(1)]
\item Delete $\mu_1$ from $\mu$ to obtain $\mu'=(\mu_2,\mu_3,\ldots)$, which belongs to $\cB_1(n+1)$ since $\mu'_1=\mu_2\ge b+2\ge 2(n+1)+2$ if $\mu'\neq\ep$.
\item Let $i\in\{1,\ldots,n+1\}$ be the smallest index such that $b\le s_i+1$. Insert a $y$-labeled $2$L-shape of size $b$ at position $i$ of $\la$ to obtain $\la'$, and set $f(\la,\mu)=(\la',\mu')$.
\end{enumerate}

\noindent\textbf{CASE 2.} If $a(\la)<b(\mu)$, let $k$ be the smallest active index of $\la$, so $a:=a(\la)=s_k<+\infty$.
\begin{enumerate}[(1)]
\item Delete the $2$L-shape at $\la_k$ from $\la$ to obtain $\la'\in\cA_1(n-1)$.
\item Insert $a$ (labeled as $y$) as the new smallest part of $\mu$ to obtain $\mu'$, and set $f(\la,\mu)=(\la',\mu')$.
\end{enumerate}

We now verify that $f$ is well-defined, size-preserving, sign-reversing, and an involution.

\begin{enumerate}[(1)]
\item \emph{Well-definedness in Case 1.} By definition of $i$, the right boundary holds (when $i\le n$). If $i=1$, there is no left boundary. Suppose $i>1$; by the minimality of $i$, we have $s_r\le b-2$ for all $1\le r<i$. In particular, $b-s_{i-1}\ge 2$, so the left boundary holds whenever $\la_{i-1}$ is labeled as $x$, and can fail only when $\la_{i-1}$ is labeled as $y$ and $s_{i-1}=b-2$. Assume for contradiction that $\la_{i-1}$ is labeled as $y$ and $s_{i-1}=b-2$. Then $s_{i-1}=b-2\ge 2n$ is even, so $\la_{i-1}=s_{i-1}-2(n-i+1)\ge 2(i-1)$ is even and labeled as $y$. Moreover, every $1\le r<i-1$ satisfies $s_r\le b-2=s_{i-1}$. Hence $i-1$ is active in $\la$, which implies $a(\la)\le s_{i-1}=b-2<b=b(\mu)$, contradicting $a(\la)\ge b(\mu)$. Thus $\la'\in\cA_1(n+1)$.

\item \emph{Well-definedness in Case 2.} As noted above, $\la'\in\cA_1(n-1)$. Moreover, $a=s_k=\la_k+2(n-k)\ge 2k+2(n-k)=2n=2(n-1)+2$ is even, and $a<b(\mu)$. Hence $\mu'\in\cB_1(n-1)$.

\item \emph{Involution property: Case 1 followed by Case 2.} Let $(\la',\mu')=f(\la,\mu)$ be obtained from Case 1 with insertion index $i$. In $\la'$, $\la'_i\ge 2i$ is even and labeled as $y$, and for every $1\le r<i$ we have $s'_r=s_r+2\le (b-2)+2=b=s'_i$. Hence $i$ is active in $\la'$. If some $j<i$ were active in $\la'$, then $\la_j=\la'_j\ge 2j$ would be even and labeled as $y$, and for every $1\le r<j$ we would have $s_r=s'_r-2\le s'_j-2=s_j$; thus $j$ would be active in $\la$, giving $a(\la)\le s_j\le b-2<b(\mu)$, a contradiction. Therefore $i$ is the smallest active index of $\la'$, so $a(\la')=s'_i=b<\mu_2=b(\mu')$. Applying Case 2 to $(\la',\mu')$ deletes the $2$L-shape at $i$ from $\la'$ and inserts $b$ back into $\mu'$, recovering $(\la,\mu)$.

\item \emph{Involution property: Case 2 followed by Case 1.} Let $(\la',\mu')=f(\la,\mu)$ be obtained from Case 2, where $k$ is the smallest active index of $\la$ and $a=s_k=b(\mu')$. The $2$L-shape sizes of $\la'$ are $s'_r=s_r-2$ for $r<k$ and $s'_r=s_{r+1}-2$ for $k\le r\le n-1$ (with $s'_n:=+\infty$). For every $1\le r<k$, since $k$ is active in $\la$, we have $s_r\le s_k=a$, so $s'_r\le a-2<a-1$. If $k\le n-1$, then $\la_{k+1}-\la_k\ge 3$ implies
\[
s'_k=s_{k+1}-2=\la_{k+1}+2(n-k-1)-2\ge (\la_k+3)+2(n-k)-4=s_k-1=a-1,
\]
so $a\le s'_k+1$ (and trivially $a\le s'_n+1$ if $k=n$). Hence $k$ is the smallest index in $\{1,\ldots,n\}$ satisfying $a\le s'_k+1$.

It remains to show that $a(\la')\ge a$. Suppose for contradiction that $\la'$ has an active index $j\in\{1,\ldots,n-1\}$ with $s'_j\le a-2$ (since $s'_j$ and $a$ are both even).
\begin{itemize}
\item If $j<k$, then $\la_j=\la'_j\ge 2j$ is even and labeled as $y$, and for every $1\le r<j$ we have $s_r=s'_r+2\le s'_j+2=s_j$, so $j$ is active in $\la$, contradicting the minimality of $k$.
\item If $j\ge k$ (so $k\le n-1$), then since $j$ is active in $\la'$ and $k\le j$, we have $s'_j\ge s'_k\ge a-1$, a contradiction.
\end{itemize}
Therefore $a(\la')\ge a=b(\mu')$. Applying Case 1 to $(\la',\mu')$ inserts $a$ at position $k$ of $\la'$ and deletes $a$ from $\mu'$, recovering $(\la,\mu)$.

\item \emph{Size preservation, sign reversal, and \eqref{gf:A-B canceled}.} In both cases, $|\la'|+|\mu'|=|\la|+|\mu|$, the moved part retains the label $y$, and $\ell(\mu')=\ell(\mu)\pm 1$, which gives \eqref{f:sign change}. Since $f$ fixes $\cF$ pointwise and pairs off $(\cA_1\times\cB_1)\setminus\cF$ into size-preserving, sign-reversing $2$-cycles, \eqref{gf:A-B canceled} follows immediately.
\end{enumerate}
\end{proof}

\begin{example}\label{eg:f}
Denote a part $p$ labeled as $y$ by $p_y$ and a part $p$ labeled as $x$ by $p$. For $|\la|+|\mu|=10$, the non-fixed pairs matched by $f$ are
\\

\begin{minipage}[c]{0.5\textwidth}
\centering
\begin{tabular}{r|l}
$-$ & $+$\\
$(\ep, 10_y)$ & $(10_y, \ep)$\\
$(2, 8_y)$ & $(2+8_y, \ep)$\\
$(2_y, 8_y)$ & $(\ep, 2_y+8_y)$\\
$(4, 6_y)$ & $(4+6_y, \ep)$\\
$(4_y, 6_y)$ & $(\ep, 4_y+6_y)$\\
\end{tabular}
\end{minipage}
\begin{minipage}[c]{0.5\textwidth}
\centering
\begin{tabular}{r|l}
$-$ & $+$\\
$(6, 4_y)$ & $(2_y+8, \ep)$\\
$(6_y, 4_y)$ & $(2_y+8_y, \ep)$\\
$(1+3, 6_y)$ & $(1+3+6_y, \ep)$\\
$(1+3_y, 6_y)$ & $(1+3_y+6_y, \ep)$\\
\end{tabular}
\end{minipage}
\medskip

\noindent and the fixed points in $\cF$ are:
\begin{itemize}
\item in $\cA_1(1)\times \cB_1(1)$: $\{(10, \ep)\}$;

\item in $\cA_1(2)\times \cB_1(2)$: $\{(1+9, \ep), (1_y+9, \ep), (1+9_y, \ep), (1_y+9_y, \ep), (2+8, \ep), (3+7, \ep), (3_y+7, \ep), (3+7_y, \ep), (3_y+7_y, \ep), (4+6, \ep)\}$;

\item in $\cA_1(3)\times \cB_1(3)$: $\{(1+2+7, \ep), (1+2_y+7, \ep), (1+2+7_y, \ep), (1+2_y+7_y, \ep), (1+3+6, \ep), (1+3_y+6, \ep), (1+4+5, \ep), (1_y+4+5, \ep), (1+4+5_y, \ep), (1_y+4+5_y, \ep), (2+3+5, \ep), (2+3+5_y, \ep)\}$;

\item in $\cA_1(4)\times \cB_1(4)$: $\{(1+2+3+4, \ep), (1+2+3+4_y, \ep)\}$.
\end{itemize}
\end{example}

\begin{proof}[Proof of Theorem \ref{thm:3}]
By~\eqref{gf:A times B} and Lemma~\ref{lem:f and fixed pt}, the left-hand side of \eqref{7} (rewritten as \eqref{32}) equals
\[
\sum_{(\la,\mu)\in\cF}\wt(\la,\mu)q^{|(\la,\mu)|}.
\]
For the right-hand side of \eqref{7}, we have
\begin{align*}
(-xq^2; q^2)_{\infty}\sum_{n\geq 0}\frac{x^nq^{n^2}(-y/x; q^2)_{n}}{(q^2; q^2)_n}
&=(-xq^2; q^2)_{\infty}\sum_{n\geq 0}\frac{q^{n^2}(x+y)(x+yq^2)\cdots (x+yq^{2n-2})}{(q^2; q^2)_n}.
\end{align*}

We interpret this as the generating function over $\cA_2\times\cB_2:=\bigcup_{m\ge 0}\cA_2(m)\times\cB_2$, where:
\begin{itemize}
\item $\cA_2(m)$ is the set of partitions $\beta=(\beta_1,\ldots,\beta_m)$ into distinct odd parts satisfying $\ell(\beta)=m$, each part labeled as $x$ or $y$, such that $\beta_{i+1}-\beta_{i}\geq 4$ whenever $\beta_i$ is labeled as $y$ (with $\beta_{m+1}=+\infty$);
\item $\cB_2$ is the set of partitions $\nu$ into distinct even parts, each labeled as $x$.
\end{itemize}
Each pair $(\beta,\nu)\in\cA_2\times\cB_2$ has size $|(\beta,\nu)|:=|\beta|+|\nu|$ and weight $\wt(\beta,\nu)$ equal to the product of the labels of all parts in $\beta$ and $\nu$. Thus it suffices to construct a size- and weight-preserving bijection $g:\cF\to\cA_2\times\cB_2$.

Since every pair in $\cF$ has the form $(\la,\ep)$ where $\la\in\cA_1$ has no active index, we identify $\cF$ with the set of such partitions $\la$. Let $\cC$ be the set of labeled partitions $\gamma=(\gamma_1,\ldots,\gamma_n)$ into distinct positive parts (labeled as $x$ or $y$) satisfying:
\begin{enumerate}[(1)]
\item if $\gamma_r$ is odd and labeled as $y$, then $\gamma_{r+1}-\gamma_r\ge 3$ (with $\gamma_{n+1}=+\infty$);
\item if $\gamma_r$ is even and labeled as $y$, then $r\ge 2$, $\gamma_{r-1}=\gamma_r-1$ (so $\gamma_{r-1}$ is odd), $\gamma_{r-1}$ is labeled as $x$, and $\gamma_{r+1}-\gamma_r\ge 2$ (with $\gamma_{n+1}=+\infty$).
\end{enumerate}
We call an even $y$-labeled part $\la_k$ \emph{paired} if $k\ge 2$, $\la_{k-1}=\la_k-1$, and $\la_{k-1}$ is labeled as $x$; otherwise we call it \emph{unpaired}. We construct $g=\Psi\circ\Phi$ via two bijections $\Phi:\cF\to\cC$ and $\Psi:\cC\to\cA_2\times\cB_2$.

\medskip
\noindent\textbf{Step 1: The bijection $\Phi:\cF\to\cC$.}
It is convenient to encode any labeled partition $\la=(\la_1,\ldots,\la_n)$ by its labeled $2$L-shape sequence $s(\la):=(s_1,\ldots,s_n)$, where $s_r:=\la_r+2(n-r)$ carries the same label ($x$ or $y$) as $\la_r$, and we set $s_{n+1}:=+\infty$ by convention. Since $\la_r=s_r-2(n-r)$ has the same parity as $s_r$, the conditions on $\la$ translate directly into $s$:
\begin{itemize}
\item $\la$ has distinct positive parts if and only if $s_1\ge 2n-1$ and $s_{r+1}-s_r\ge -1$ for all $1\le r<n$;
\item $\la\in\cA_1(n)$ if and only if, in addition, $s_{r+1}-s_r\ge 1$ whenever $s_r$ is labeled as $y$;
\item $\la\in\cF$ if and only if $\la\in\cA_1(n)$ and for every even $y$-labeled entry $s_k$, there exists $m<k$ with $s_m>s_k$ (indeed, if $\la_k<2k$ then $s_k\le 2n-2<2n-1\le s_1$, so $m=1$ works; if $\la_k\ge 2k$, this is the negation of condition~(2) in Definition~\ref{def:active});
\item an even $y$-labeled entry $s_r$ is paired if and only if $r\ge 2$, $s_{r-1}=s_r+1$, and $s_{r-1}$ is labeled as $x$; thus $\gamma\in\cC$ if and only if $s_1\ge 2n-1$, $s_{r+1}-s_r\ge -1$ for all $r$, every odd $y$-labeled entry satisfies $s_{r+1}-s_r\ge 1$, and every even $y$-labeled entry $s_r$ is paired and satisfies $s_{r+1}-s_r\ge 0$.
\end{itemize}
Crucially, deleting the $2$L-shape at position $k$ and reinserting it at position $j$ simply moves the labeled entry $s_k$ from position $k$ to position $j$ in $s$, shifting the intervening entries by one position without changing any values or labels.

We now define $\Phi:\cF\to\cC$ on $s$-sequences. Start with $s^{(0)}=s(\la)$ for $\la\in\cF$. While the current sequence $s$ has an unpaired even $y$-labeled entry, let $k$ be the smallest index of such an entry, let $j-1$ be the largest index in $\{1,\ldots,k-2\}$ such that $s_{j-1}\ge s_k+1$, and move $s_k$ (with label $y$) to position $j$ (immediately after $s_{j-1}$). Repeat until no unpaired even $y$-labeled entry remains, and let $\Phi(\la)\in\cC$ be the resulting partition.

We verify that $\Phi$ is well-defined and terminates in $\cC$:
\begin{enumerate}[(1)]
\item \emph{Existence of $j$, preservation of invariants, and absence of displacement.} We maintain inductively that $s_1\ge 2n-1$, $s_{r+1}-s_r\ge -1$ for all $r$, every odd $y$-labeled entry satisfies $s_{r+1}-s_r\ge 1$, every even $y$-labeled entry satisfies $s_{r+1}-s_r\ge 0$, and no paired even $y$-labeled entry is ever displaced. These hold for $s^{(0)}\in\cF$. At the start of any step, since the index $k$ is the smallest for unpaired even $y$-labeled entry and no paired even $y$-labeled entry was displaced earlier, $s_k$ still satisfies $s_{k+1}-s_k\ge 1$, and $k\ge 2$ (position $1$ is never altered, and $s_1$ cannot be even and $y$-labeled in $s^{(0)}\in\cF$). Since $s_k$ is unpaired and $s_{k-1}$ cannot be $y$-labeled with $s_{k-1}=s_k+1$, we have $s_{k-1}\le s_k$.

Because $s^{(0)}\in\cF$, some entry $>s_k$ initially lay to the left of $s_k$; as every step only moves entries to the left, there still exists $m<k$ with $s_m\ge s_k+1$ (and $m\le k-2$ since $s_{k-1}\le s_k$). Taking $j-1$ to be the largest index in $\{m,\ldots,k-2\}$ with $s_{j-1}\ge s_k+1$ gives $s_j\le s_k$ and $s_j\ge s_{j-1}-1\ge s_k$, whence $s_{j-1}=s_k+1$ and $s_j=s_k$. Since $s_k$ is even, $s_{j-1}$ is odd, and $s_j-s_{j-1}=-1<1$ forces $s_{j-1}$ to be labeled as $x$.

Removing $s_k$ from position $k$ gives $s_{k+1}-s_{k-1}=(s_{k+1}-s_k)+(s_k-s_{k-1})\ge 1$ (satisfying both $y$-gap invariants if $s_{k-1}$ is labeled as $y$), while inserting $s_k$ between $s_{j-1}=s_k+1$ and $s_j=s_k$ makes $s_k$ paired with $s_{j-1}$ and yields an allowed gap $s_j-s_k=0$. All other consecutive differences and $s_1$ are unchanged, so all invariants persist.

Furthermore, $s_j$ cannot be a paired even $y$-labeled entry. If $s_j$ was already paired in $s^{(0)}$, then $s_{j+1}-s_j\ge 1$, so $s_{j+1}\ge s_k+1$; this precludes $j+1=k$ (as $s_j=s_k$) and contradicts the maximality of $j-1$ if $j+1<k$. If instead $s_j$ became paired at an earlier step $t'$ by moving $s_{k_{t'}}=s_j=s_k$, then the entry $p_1$ immediately to the right of $k_{t'}$ prior to step $t'$ satisfied $p_1\ge s_{k_{t'}}+1=s_k+1$. If $p_1$ was itself moved to the left of $j$ at some later step $t''$, then the entry $p_2$ immediately to its right prior to step $t''$ satisfied $p_2\ge p_1+1>s_k+1$. Repeating this argument yields a strictly increasing chain $s_k<p_1<p_2<\cdots$, which cannot reach $s_k$ and must end at an entry $>s_k$ still lying strictly between $j$ and $k$ at the current step, again contradicting the maximality of $j-1$. Thus no paired even $y$-labeled entry is ever displaced.

\item \emph{Termination.} Since $s_j=s_k$ is even, $j<k$, and $s_j$ is neither an unpaired nor a paired even $y$-labeled entry, $s_j$ must be labeled as $x$. Moving $s_k$ (labeled as $y$) to position $j$ shifts $s_j$ (and any other $x$-labeled entries in $\{j,\ldots,k-1\}$) to the right by $1$. Hence the sum of indices of $x$-labeled entries strictly increases at every step, so $\Phi$ terminates in finitely many steps at a partition $\gamma\in\cC$.
\end{enumerate}

Conversely, define $\Phi^{-1}:\cC\to\cF$ on $s$-sequences as follows. Given $\gamma\in\cC$ with $s=s(\gamma)$, while $s$ has a $y$-labeled entry $s_j$ ($j<n$) with $s_{j+1}-s_j<1$, pick the smallest such index $j$ and apply the \emph{right-move} $R_j(s)$: move $s_j$ to the right, placing it immediately before the first entry $s_r\ge s_j+1$ with $r>j$ (i.e., at position $k=r-1$, or at $k=n$ if no such $r$ exists).

\begin{enumerate}[(1)]
\item \emph{Well-definedness and termination of $\Phi^{-1}$.} We verify inductively that every odd $y$-labeled entry $s_i$ satisfies $s_{i+1}-s_i\ge 1$, every even $y$-labeled entry $s_i$ satisfies $s_{i+1}-s_i\ge 0$, and every even $y$-labeled entry $s_i$ with $s_{i+1}=s_i$ is paired and has $s_{i+1}$ labeled as $x$. These hold for $s(\gamma)\in\cC$. At any step choosing the smallest violating $j$ (i.e., $s_{j+1}-s_j<1$), $s_j$ is even and paired ($s_{j-1}=s_j+1$ is odd and labeled as $x$) with $s_{j+1}=s_j$ labeled as $x$. Removing $s_j$ gives $s_{j+1}-s_{j-1}=-1$ and preserves all other gaps.

Since $j\ge 2$, the first entry $s_1\ge 2n-1$ is unchanged. By definition of $k$, the entry $s_k$ immediately before the insertion position satisfies $s_k\le s_j$, and the entry $s_{k+1}$ immediately after it satisfies $s_{k+1}\ge s_j+1$. The left gap $s_j-s_k\ge 0$ can fail to be $\ge 1$ only if $s_k=s_j$; hence it could violate the gap invariants only if $s_k$ were an even $y$-labeled entry with $s_k=s_j$. However, $k>j+1$ since $s_{j+1}$ is labeled as $x$. If $s_k$ were paired, then $k-1>j$ and $s_{k-1}=s_k+1=s_j+1$ would contradict the minimality of $k$; if $s_k$ were unpaired, then since $\Phi^{-1}$ creates no new violations and always picks the smallest violating index, $s_k$ was placed at $k$ by an earlier right-move from some $j'<j$ past $s_{j-1}=s_j+1$, forcing $s_k=s_{j'}\ge s_{j-1}=s_j+1>s_j$, a contradiction as well. Moreover, since $s_k\le s_j<s_{k+1}$, we cannot have $s_k=s_{k+1}+1$, so inserting $s_j$ between $s_k$ and $s_{k+1}$ never splits a pair. Hence all pairs other than $(s_{j-1},s_j)$ remain paired, the moved entry at $k$ satisfies $s_{k+1}-s_j\ge 1$, and all invariants persist.

Since $s_{j+1}$ is labeled as $x$, each right-move strictly decreases the sum of indices of $x$-labeled entries, so $\Phi^{-1}$ terminates in a partition $\la\in\cA_1(n)$. Finally, every even $y$-labeled entry $s_r$ in $s(\gamma)$ starts with $s_{r-1}=s_r+1>s_r$ immediately to its left, and right-moves only shift $y$-labeled entries to the right, so an entry $>s_r$ remains to the left of $s_r$ in $\Phi^{-1}(\gamma)$. Thus $\Phi^{-1}(\gamma)\in\cF$.

\item \emph{Mutual inverses.} At each step $s^{(t-1)}\to s^{(t)}$ of $\Phi^{-1}$ moving $s_j$ to $k$, by minimality of $k$ the entry at $k$ in $s^{(t)}$ is unpaired, all even $y$-labeled entries at indices $<k$ remain paired, and $j-1$ is the largest index in $\{1,\ldots,k-2\}$ with $s^{(t)}_{j-1}\ge s^{(t)}_k+1$ (as $s^{(t)}_{j-1}=s_j+1$ and $s^{(t)}_r\le s_j$ for $j\le r<k$). Hence one step of $\Phi$ on $s^{(t)}$ recovers $s^{(t-1)}$, giving $\Phi\circ\Phi^{-1}=\mathrm{id}_{\cC}$.

Conversely, let $s^{(0)}\to s^{(1)}\to\cdots\to s^{(T)}=s(\gamma)$ be the steps of $\Phi$ on $\la\in\cF$, where step $t$ moves $k_t$ to $j_t$. By Step~1(1), in $s^{(t-1)}$ we have $s^{(t-1)}_{k_t+1}\ge s^{(t-1)}_{k_t}+1$ and $s^{(t-1)}_r\le s^{(t-1)}_{k_t}$ for all $r\in\{j_t,\ldots,k_t-1\}$, so $R_{j_t}(s^{(t)})=s^{(t-1)}$. Furthermore, on sequences reachable from $\cC$ by right-moves $R_j$ at paired even $y$-labeled entries with $s_{j+1}=s_j$, no move splits a pair, and any two violating paired even $y$-labeled entries $j_1<j_2$ (with $j_2\ge j_1+3$) targeting $k_1$ and $k_2$ satisfy $k_1\notin\{j_2-1,j_2\}$: if $k_1\le j_2-2$, then $R_{j_1}$ and $R_{j_2}$ act on disjoint intervals and commute; if $k_1\ge j_2+1$, then $s_{j_1}\ge s_{j_2}+2$ (as $s_{j_1}$ passes $s_{j_2-1}=s_{j_2}+1$), which implies $s_{k_1+1}\ge s_{j_1}+1>s_{j_2}+1$ and hence $k_2\le k_1$. Consequently, both $R_{j_2-1}(R_{j_1}(s))$ and $R_{j_1}(R_{j_2}(s))$ place $s_{j_2}$ immediately before $s_{k_2+1}$ (or immediately before $s_{j_1}$ when $k_2=k_1$) and $s_{j_1}$ immediately before $s_{k_1+1}$, so $R_{j_2-1}(R_{j_1}(s))=R_{j_1}(R_{j_2}(s))$. Since every right-move strictly decreases the sum of indices of $x$-labeled entries, every right-move sequence terminates, and by local confluence every $\gamma\in\cC$ has a unique normal form in $\cA_1$. As $s(\gamma)=s^{(T)}\to\cdots\to s^{(0)}\in\cA_1$ and $\Phi^{-1}(\gamma)$ are both right-move sequences from $s(\gamma)$ to $\cA_1$, we conclude $\Phi^{-1}(\Phi(\la))=\la$.
\end{enumerate}

\medskip
\noindent\textbf{Step 2: The bijection $\Psi:\cC\to\cA_2\times\cB_2$.}
Given $\gamma\in\cC$, for every even $y$-labeled part $\gamma_r$, exchange its label $y$ with the label $x$ of $\gamma_{r-1}=\gamma_r-1$. Let $\beta$ consist of all odd parts (with their resulting labels) and $\nu$ consist of all even parts (all now labeled as $x$). Clearly $\nu\in\cB_2$. If an odd part $\beta_i$ is labeled as $y$, then either $\beta_i$ was already labeled as $y$ in $\gamma$ (so the next part in $\gamma$, and hence $\beta_{i+1}$, is at least $\beta_i+3$, forcing $\beta_{i+1}-\beta_i\ge 4$ by parity), or $\beta_i$ received $y$ from $\beta_i+1$ in $\gamma$ (since $\gamma$ satisfies $\gamma_{r+1}-\gamma_r\ge 2$ for every even $y$-labeled part, the next part in $\gamma$ after $\beta_i+1$ is at least $\beta_i+3$, so the next odd part $\beta_{i+1}$ satisfies $\beta_{i+1}-\beta_i\ge 4$). Hence $\beta\in\cA_2$. Conversely, given $(\beta,\nu)\in\cA_2\times\cB_2$, merging the parts of $\beta$ and $\nu$ and swapping the labels of every pair $(\beta_i,\nu_s)$ with $\beta_i$ labeled as $y$ and $\nu_s=\beta_i+1$ recovers $\gamma\in\cC$ (since $\beta_{i+1}-\beta_i\ge 4$ guarantees that any part following $\nu_s=\beta_i+1$ is at least $\beta_i+3=\nu_s+2$).

Both $\Phi$ and $\Psi$ preserve the sum of parts and the number of parts labeled as $x$ and as $y$, so $g=\Psi\circ\Phi:\cF\to\cA_2\times\cB_2$ is a size- and weight-preserving bijection, completing the proof of Theorem~\ref{thm:3}.
\end{proof}

We provide one example showing the two intermediate bijections $\Phi$ and $\Psi$, and another example which includes the complete correspondences under $g$ for all the fixed points in $\cF$ from Example~\ref{eg:f}.

\begin{example}
Consider $(\la, \ep)=(1+2+3+4+5+6+10_y+14+16+18_y,\, \ep)\in\cF$, whose labeled $2$L-shape sequence is
\[
s^{(0)}=(19, 18, 17, 16, 15, 14, 16_y, 18, 18, 18_y).
\]
The unpaired even $y$-labeled parts are $10_y$ and $18_y$. First, moving $s_7=16_y$ ($k=7$) to position $j=4$ (immediately after $s_3=17$) yields
\begin{align*}
s^{(1)}&=(19, 18, 17, 16_y, 16, 15, 14, 18, 18, 18_y),\\
\la^{(1)}&=1+2+3+4_y+6+7+8+14+16+18_y.
\end{align*}
Next, moving $s_{10}=18_y$ ($k=10$) to position $j=2$ (immediately after $s_1=19$) yields
\begin{align*}
s^{(2)}&=(19, 18_y, 18, 17, 16_y, 16, 15, 14, 18, 18),\\
\la^{(2)}&=1+2_y+4+5+6_y+8+9+10+16+18\in\cC.
\end{align*}
Applying $\Psi$ exchanges the labels in $(1,2_y)$ and $(5,6_y)$ and separates odd and even parts to obtain
\[
(\beta, \nu)=(1_y+5_y+9,\, 2+4+6+8+10+16+18)\in\cA_2\times\cB_2.
\]
\end{example}

\begin{example}
For $|\la|+|\mu|=10=|\beta|+|\nu|$, the bijection $g:\cF\to\cA_2\times\cB_2$ acts as follows:
\\

\begin{minipage}[c]{0.5\textwidth}
\centering
\begin{tabular}{r|l}
$\cF$ & $\cA_2\times \cB_2$\\
$(10, \ep)$ & $(\ep, 10)$\\
$(1+9, \ep)$ & $(1+9, \ep)$\\
$(1_y+9, \ep)$ & $(1_y+9, \ep)$\\
$(1+9_y, \ep)$ & $(1+9_y, \ep)$\\
$(1_y+9_y, \ep)$ & $(1_y+9_y, \ep)$\\
$(2+8, \ep)$ & $(\ep, 2+8)$\\
$(3+7, \ep)$ & $(3+7, \ep)$\\
$(3_y+7, \ep)$ & $(3_y+7, \ep)$\\
$(3+7_y, \ep)$ & $(3+7_y, \ep)$\\
$(3_y+7_y, \ep)$ & $(3_y+7_y, \ep)$\\
$(4+6, \ep)$ & $(\ep, 4+6)$\\
$(1+2+7, \ep)$ & $(1+7, 2)$\\
$(1+2_y+7, \ep)$ & $(1_y+7, 2)$\\
\end{tabular}
\end{minipage}
\begin{minipage}[c]{0.5\textwidth}
\centering
\begin{tabular}{r|l}
$\cF$ & $\cA_2\times \cB_2$\\
$(1+2+7_y, \ep)$ & $(1+7_y, 2)$\\
$(1+2_y+7_y, \ep)$ & $(1_y+7_y, 2)$\\
$(1+3+6, \ep)$ & $(1+3, 6)$\\
$(1+3_y+6, \ep)$ & $(1+3_y, 6)$\\
$(1+4+5, \ep)$ & $(1+5, 4)$\\
$(1_y+4+5, \ep)$ & $(1_y+5, 4)$\\
$(1+4+5_y, \ep)$ & $(1+5_y, 4)$\\
$(1_y+4+5_y, \ep)$ & $(1_y+5_y, 4)$\\
$(2+3+5, \ep)$ & $(3+5, 2)$\\
$(2+3+5_y, \ep)$ & $(3+5_y, 2)$\\
$(1+2+3+4, \ep)$ & $(1+3, 2+4)$\\
$(1+2+3+4_y, \ep)$ & $(1+3_y, 2+4)$\\
\end{tabular}
\end{minipage}
\end{example}

As a quick application of \eqref{7}, we obtain a proof of Corollary~\ref{thm:4}.

\begin{proof}[Proof of Corollary \ref{thm:4}]
Using \eqref{32} and Euler's identity \cite[Eq.~(2.2.6)]{andtp} for $(yq^{2n+2};q^2)_{\infty}$ we have
\begin{align*}
(yq^2; q^2)_{\infty}\sum_{n\geq 0}\frac{(-y/x; q^2)_nx^nq^{\binom{n+1}{2}}}{(q; q)_n(yq^2; q^2)_n}=\sum_{n\geq 0}\frac{(x+y)\cdots (x+yq^{2n-2})q^{\binom{n+1}{2}}}{(q; q)_n}\sum_{m\geq 0}\frac{(-1)^my^mq^{m^2+2mn+m}}{(q^2; q^2)_{m}}.
\end{align*}
Setting $n\to i$, $m\to j$, and $x\to 0$ yields
\begin{align*}
\sum_{i, j\geq 0}\frac{(-1)^jy^{i+j}q^{3i^2/2+j^2+2ij-i/2+j}}{(q; q)_i(q^2; q^2)_j},
\end{align*}
which is the left-hand side of \eqref{8}. On the other hand, letting $x\to 0$ on the right-hand side of \eqref{7} gives
\begin{align*}
\sum_{n\geq 0}\frac{y^nq^{2n^2-n}}{(q^2; q^2)_n},
\end{align*}
the right-hand side of \eqref{8}, as desired.
\end{proof}

Next, we use a similar but simpler argument to prove Theorem~\ref{thm:5}. First observe that
\begin{align*}
&3i^2/2-i/2=1+4+\cdots +(3i-2),\\
&j^2+2ij=(2i+1)+(2i+3)+\cdots +(2i+2j-1).
\end{align*}
Hence we can interpret the left-hand side of \eqref{9} as a weighted count over partition pairs in $\bigcup_{i,j\ge 0}\cA(i)\times \cB(i, j)$, where:
\begin{itemize}
\item $\cA(i)$ is the set of partitions $\la$ into distinct parts satisfying that
\begin{enumerate}[(1)]
\item the number of parts $\ell(\la)=i$;
\item each part is labeled as $y$ and $\la_{k+1}-\la_k\geq 3$ (with $\la_{i+1}=+\infty$).
\end{enumerate}
\item $\cB(i, j)$ is the set of partitions $\mu$ into distinct odd parts satisfying that
\begin{enumerate}[(1)]
\item the smallest part $\mu_1\geq 2i+1$ if $\mu\neq\ep$;
\item the number of parts $\ell(\mu)=j$ and each part is labeled as $y$.
\end{enumerate}
\end{itemize}
Each pair $(\la,\mu)$ is assigned a sign of $(-1)^{\ell(\mu)}$. Next, we associate two values $c(\la)$ and $d(\mu)$ with each pair $(\la,\mu)$.
\begin{Def}
Given $(\la, \mu)\in \cA(i)\times \cB(i, j)$, let $c(\la)$ be the size of the $2$L-shape at the smallest odd part $\la_k$ of $\la$ (with $c(\la):=+\infty$ if $\la$ has no odd part), and let $d(\mu):=\mu_1$ (with $d(\mu):=+\infty$ if $\mu=\ep$).
\end{Def}

\begin{proof}[Proof of Theorem \ref{thm:5}]
We define a sign-reversing involution $\wf$ on $\bigcup_{i,j\ge 0}\cA(i)\times \cB(i, j)$. Note that in any $\la\in\cA(i)$, the gap condition $\la_{r+1}-\la_r\ge 3$ implies that the $2$L-shape sizes $s_r=\la_r+2(i-r)$ are strictly increasing ($s_{r+1}-s_r\ge 1$) and $s_1\ge 2i-1$, so any odd integer $d\ge 2i+1$ has a unique valid insertion position as a $2$L-shape into $\la$. We define $\wf(\la,\mu)=(\la',\mu')$ as follows (fixing pairs with $c(\la)=d(\mu)=+\infty$):

\noindent\textbf{CASE 1.} If $c(\la)\geq d(\mu)$, delete $d(\mu)=\mu_1$ from $\mu$ and insert it into $\la$ as a new $2$L-shape to get $(\la', \mu')\in\cA(i+1)\times\cB(i+1,j-1)$.

\noindent\textbf{CASE 2.} If $c(\la)<d(\mu)$, delete the $2$L-shape of size $c(\la)$ from $\la$ and insert $c(\la)$ into $\mu$ as the new smallest part to get $(\la', \mu')\in\cA(i-1)\times\cB(i-1,j+1)$.

By arguments completely analogous to (yet simpler than) the proof of Lemma~\ref{lem:f and fixed pt}, $\wf$ is a well-defined, size-preserving, sign-reversing involution; see Example~\ref{eg:wf}. 

It remains to characterize the set of fixed points. For every $n\ge 0$, let $\cG(n)$ denote the set of partitions $\ga$ into distinct even parts satisfying:
\begin{enumerate}[(1)]
\item the number of parts $\ell(\ga)=n$;
\item each part is labeled as $y$ and $\ga_{r+1}-\ga_r\geq 4$ (with $\ga_{n+1}:=+\infty$).
\end{enumerate}

The set of fixed points under $\wf$ consists of all pairs $(\ga,\ep)$ where $\ga\in\cG(n)$ for some $n\ge 0$. Since the base partition in $\cG(n)$ is
\[
2+6+\cdots +(4n-2)=2n^2,
\]
the generating function of the fixed points is given by
\[
\sum_{n\geq 0}\sum_{\ga\in\cG(n)}y^{\ell(\ga)}q^{|\ga|}=\sum_{n\geq 0}\frac{y^nq^{2n^2}}{(q^2; q^2)_n},
\]
which is the right-hand side of \eqref{9} and thus completes the proof.
\end{proof}

\begin{example}\label{eg:wf}
For $|\la|+|\mu|=14$, the involution $\wf$ pairs the non-fixed elements as follows:
\begin{center}
\begin{minipage}[t]{0.5\textwidth}
\centering
\begin{tabular}{r|l}
$+$ & $-$\\
$(\ep, 1+13)$ & $(1, 13)$\\
$(\ep, 3+11)$ & $(3, 11)$\\
$(\ep, 5+9)$ & $(5, 9)$\\
$(2, 3+9)$ & $(1+4, 9)$\\
$(2, 5+7)$ & $(2+5, 7)$\\
$(4, 3+7)$ & $(1+6, 7)$\\
$(6, 3+5)$ & $(1+8, 5)$\\
$(14, \ep)$ & \\
\end{tabular}
\end{minipage}%
\begin{minipage}[t]{0.5\textwidth}
\centering
\begin{tabular}{r|l}
$+$ & $-$\\
$(1+13, \ep)$ & $(11, 3)$\\
$(2+12, \ep)$ & \\
$(3+11, \ep)$ & $(9, 5)$\\
$(4+10, \ep)$ & \\
$(5+9, \ep)$ & $(7, 7)$\\
$(1+4+9, \ep)$ & $(2+7, 5)$\\
$(1+5+8, \ep)$ & $(3+6, 5)$\\
\end{tabular}
\end{minipage}
\end{center}
The fixed points are $(14, \ep)$, $(2+12, \ep)$, and $(4+10, \ep)$.
\end{example}

\begin{proof}[Proof of Corollary~\ref{coro:four double sums}]
Setting $y=q$ and $y=q^3$ in \eqref{8} yields \eqref{11} and \eqref{13}, respectively. Setting $y=1$ and $y=q^2$ in \eqref{9} yields \eqref{10} and \eqref{12}, respectively.
\end{proof}

\section{Proofs of Theorems \ref{thm:41} and \ref{thm:43}}\label{sec:4}

\begin{proof}[Proof of Theorem \ref{thm:41}]
We take the same approach of building the sum side of \eqref{41} via base partitions and increments. To recognize the base partition, we decompose the exponent of $q$ in the summand to obtain
\begin{align*}
4i^2+2j^2+2k^2+4ij+4ik+2jk-j&=(4i^2)+(2j^2-j+4ij)+(2k^2+4ik+2jk)\\
&=[1, 3]+[5, 7]+\cdots +[(4i-3), (4i-1)]\\
&\quad +(4i+1)+(4i+5)+\cdots +(4i+4j-3)\\
&\quad +(4i+2j+2)+(4i+2j+6)+\cdots+(4i+2j+4k-2).
\end{align*}
By comparing with the base partition $\beta$ in the proof of Theorem~\ref{thm:1} (the $d=2$ case), we need only show that the singletons on both sides are consistent. More precisely, we construct a size- and length-preserving bijection $\Theta$ between the following two sets:
\begin{itemize}
\item $\cR_3$, the set of partitions $\la$ into parts differing by at least $3$;
\item $\cO_4\times \cE_4$, the set of partition pairs $(\mu^{\o}, \mu^{\e})$ where $\mu^{\o}$ is a partition into odd parts differing by at least $4$, and $\mu^{\e}$ is a partition into even parts differing by at least $4$ with smallest part $\ge 2\ell(\mu^{\o})+2$ (if $\mu^{\e}\neq\ep$).
\end{itemize}
(Since $\Theta$ will clearly commute with adding $4i$ to every part, it restricts to a bijection between partitions in $\cR_3$ with smallest part $\ge 4i+1$ and pairs $(\mu^{\o},\mu^{\e})\in\cO_4\times\cE_4$ with smallest parts $\ge 4i+1$ and $\ge 4i+2\ell(\mu^{\o})+2$, respectively.)

Given $\la\in \cR_3$ with $\ell:=\ell(\la)$, let $(\la_{m_1}, \ldots, \la_{m_k})_<$ be all the even parts of $\la$ (if $k=0$, set $\Theta(\la):=(\la,\ep)$). We peel off $2$L-shapes at these even parts starting from the largest even part $\la_{m_k}$; that is, we successively remove one part and subtract $2$ from every larger part, obtaining the $2$L-shape sizes
\begin{align*}
s_k&=\la_{m_k}+2(\ell-m_k),\\
s_{k-1}&=\la_{m_{k-1}}+2(\ell-1-m_{k-1}),\\
&\qquad\vdots\\
s_{1}&=\la_{m_1}+2(\ell-(k-1)-m_1)
\end{align*}
in that order. Note that removing a $2$L-shape at any position $m$ of a partition $\gamma\in\cR_3$ always yields a partition $\tilde{\gamma}\in\cR_3$: if $1<m<\ell(\gamma)$, then $\tilde{\gamma}_m-\tilde{\gamma}_{m-1}=(\gamma_{m+1}-2)-\gamma_{m-1}\ge 3+3-2=4$, and if $m=1<\ell(\gamma)$, then $\tilde{\gamma}_1=\gamma_2-2\ge \gamma_1+1\ge 2$, while all other consecutive differences are unchanged.

Set $\mu^{\e}:=(s_1, \ldots, s_k)$ and let $\mu^{\o}$ be the remaining partition of length $\ell-k$. To verify that $\mu^{\e}\in \cE_4$, we compute, for $1\le r\le k-1$,
\begin{align*}
s_{r+1}-s_r&=[\la_{m_{r+1}}+2(\ell-(k-r-1)-m_{r+1})]-[\la_{m_r}+2(\ell-(k-r)-m_r)]\\
&=(\la_{m_{r+1}}-\la_{m_r})-2(m_{r+1}-m_r)+2.
\end{align*}
There are two cases:
\begin{itemize}
\item \textbf{Case 1:} $m_{r+1}=m_r+1$. Then $\la_{m_r}$ and $\la_{m_{r+1}}$ are adjacent even parts in $\la\in\cR_3$, so by parity $s_{r+1}-s_r=\la_{m_{r+1}}-\la_{m_r}\ge 4$.
\item \textbf{Case 2:} $m_{r+1}=m_r+p$ with $p\ge 2$. Then there are $p-1$ odd parts between $\la_{m_r}$ and $\la_{m_{r+1}}$ in $\la$, so $\la_{m_{r+1}}-\la_{m_r}\ge 3+4(p-2)+3=4p-2$, whence $s_{r+1}-s_r\ge (4p-2)-2p+2=2p\ge 4$.
\end{itemize}
Furthermore, $\la_{m_1}\ge 2m_1$: this is immediate if $m_1=1$ (as $\la_1$ is even and positive), while if $m_1\ge 2$, the first $m_1-1$ parts are odd and differ by at least $4$, giving $\la_{m_1}\ge 1+4(m_1-2)+3=4m_1-4\ge 2m_1$. Hence
\[
s_1=(\la_{m_1}-2m_1)+2(\ell-k)+2\ge 2\ell(\mu^{\o})+2,
\]
so $\mu^{\e}\in\cE_4$.

Next, since peeling a $2$L-shape preserves the parity of all remaining parts, every part of $\mu^{\o}$ is odd. If $t\ge 0$ even parts lie between two consecutive odd parts $\la_a<\la_b$ of $\la$, then $\la_b-\la_a\ge 4$ for $t=0$ and $\la_b-\la_a\ge 3+4(t-1)+3=4t+2$ for $t\ge 1$; peeling those $t$ even parts reduces $\la_b-\la_a$ by $2t$, leaving a gap of at least $2t+2\ge 4$ in $\mu^{\o}$. Similarly, if $t_0\ge 1$ even parts precede the smallest odd part $\la_a$, then $\la_a\ge (2+4(t_0-1))+3=4t_0+1$, so $\mu^{\o}_1=\la_a-2t_0\ge 2t_0+1\ge 3$. Thus $\mu^{\o}\in\cO_4$, and $\Theta(\la):=(\mu^{\o},\mu^{\e})\in\cO_4\times\cE_4$.

Conversely, given $(\mu^{\o},\mu^{\e})\in\cO_4\times\cE_4$ with $\ell(\mu^{\o})=j$ and $\mu^{\e}=(s_1,\ldots,s_k)$ with $s_1\ge 2j+2$, we define $\Theta^{-1}(\mu^{\o},\mu^{\e})$ by setting $\gamma^{(0)}:=\mu^{\o}$ and inductively inserting $s_1,\ldots,s_k$ in order as $2$L-shapes into $\gamma^{(0)}$ to obtain $\gamma^{(1)},\ldots,\gamma^{(k)}\in\cR_3$.

In general, for any $\gamma=(\gamma_1,\ldots,\gamma_m)\in\cR_3$ with $2$L-shape sizes $u_t:=\gamma_t+2(m-t)$ ($1\le t\le m$, with $u_0:=-\infty$ and $u_{m+1}:=+\infty$) and any even integer $s\ge 2m+2$, inserting $s$ as a $2$L-shape at position $p\in\{1,\ldots,m+1\}$ yields the partition $\gamma'$ defined by $\gamma'_t=\gamma_t$ ($t<p$), $\gamma'_p=s-2(m+1-p)\ge 2p\ge 2$ (even), and $\gamma'_t=\gamma_{t-1}+2$ ($t>p$). Its $2$L-shape sizes are $u'_t=u_t+2$ ($t<p$), $u'_p=s$, and $u'_t=u_{t-1}+2$ ($t>p$). Checking the boundary gaps around $p$ shows that $\gamma'\in\cR_3$ if and only if
\[
\gamma'_p-\gamma'_{p-1}=s-u_{p-1}\ge 3 \quad\text{and}\quad \gamma'_{p+1}-\gamma'_p=u_p+4-s\ge 3,
\]
that is, $u_{p-1}\le s-3$ and $u_p\ge s-1$. Since $\gamma\in\cR_3$, we have $u_{t+1}-u_t=\gamma_{t+1}-\gamma_t-2\ge 1$, so $u_1<\cdots<u_m$ is strictly increasing. Consequently, a valid insertion position $p$ exists and is unique if and only if $s-2\notin\{u_1,\ldots,u_m\}$.

We verify inductively for $r=1,\ldots,k$ that $\gamma^{(r)}\in\cR_3$ is uniquely well-defined and that its even parts lie at positions $p_1<\cdots<p_r$ with $2$L-shape sizes $u^{(r)}_{p_t}=s_t+2(r-t)$ ($1\le t\le r$). For $r=1$, every part of $\gamma^{(0)}=\mu^{\o}$ is odd, so every $u^{(0)}_t$ is odd and cannot equal the even integer $s_1-2$; since $s_1\ge 2j+2$, there is a unique valid insertion position $p_1$, giving $\gamma^{(1)}\in\cR_3$ with $u^{(1)}_{p_1}=s_1$. Now suppose the claim holds for $r-1\ge 1$. Since $\mu^{\e}\in\cE_4$, we have $s_r\ge s_1+4(r-1)\ge 2(j+r-1)+2=2\ell(\gamma^{(r-1)})+2$. Moreover, every odd part of $\gamma^{(r-1)}$ has an odd $2$L-shape size (hence $\neq s_r-2$), while for each $1\le t\le r-1$, since $s_r-s_t\ge 4(r-t)$, the even $2$L-shape size at $p_t$ satisfies
\[
u^{(r-1)}_{p_t}=s_t+2(r-1-t)\le s_r-4(r-t)+2(r-1-t)=s_r-2(r-t)-2\le s_r-4<s_r-2.
\]
Thus $s_r-2$ does not appear in $u^{(r-1)}$, so $s_r$ has a unique valid insertion position $p_r$ in $\gamma^{(r-1)}$, producing $\gamma^{(r)}\in\cR_3$. Because $u^{(r-1)}_{p_{r-1}}=s_{r-1}\le s_r-4<s_r-1$, we must have $p_r>p_{r-1}$. Inserting $s_r$ at $p_r$ leaves $p_1,\ldots,p_{r-1}$ unchanged, increases each $u^{(r-1)}_{p_t}$ ($t<r$) by $2$, and sets $u^{(r)}_{p_r}=s_r$, completing the induction.

Setting $\Theta^{-1}(\mu^{\o},\mu^{\e}):=\gamma^{(k)}\in\cR_3$, we have $\ell(\gamma^{(k)})=\ell(\mu^{\o})+\ell(\mu^{\e})$ and $|\gamma^{(k)}|=|\mu^{\o}|+|\mu^{\e}|$. Since the even parts of $\gamma^{(k)}$ lie at $p_1<\cdots<p_k$, peeling them in reverse order reverses the insertions step by step, so $\Theta\circ\Theta^{-1}=\mathrm{id}_{\cO_4\times\cE_4}$. Conversely, starting from $\la\in\cR_3$, each intermediate partition obtained during the construction of $\Theta(\la)$ belongs to $\cR_3$; by the uniqueness of the valid insertion position at each step, $\Theta^{-1}$ reinserts each $s_r$ at $m_r$, giving $\Theta^{-1}\circ\Theta=\mathrm{id}_{\cR_3}$.

Therefore $\Theta:\cR_3\to\cO_4\times\cE_4$ is a bijection, confirming that the singletons are consistent with those in the proof of Theorem~\ref{thm:1}. Applying the same forward or backward moves on the pairs $[a,a+2]$ then yields the Rogers--Ramanujan partition. Moreover, in the above proof $\ots(\la)=\ots(\mu^{\o})$ and $\ets(\la)=\ets(\mu^{\e})$, meaning that the singletons in the proof of Theorem~\ref{thm:1} are refined by parity. This completes the proof.
\end{proof}

We use a concrete example to illustrate $\Theta$ and its inverse $\Theta^{-1}$. We list in Table~\ref{tab:R16-Theta} all $17$ partitions in $\cR(16)$, their pair-singleton decompositions $\beta(\la)=(\pi;\sigma)$ (with $\pi$ being the pairs and $\sigma$ being the singletons), the images $\Theta(\sigma)\in\cO_4\times\cE_4$, and the associated partition statistics $\ots(\la)$ and $\ets(\la)$.

\begin{example}
Take $\la=(2, 5, 8, 12, 15)\in\cR_3$ of length $\ell=5$ and weight $42$. Its even parts lie at positions $(m_1,m_2,m_3)=(1,3,4)$. Peeling off $2$L-shapes from the largest even part down to the smallest gives:
\begin{align*}
(2, 5, 8, \underline{12}, 15) &\xrightarrow{s_3=12+2(5-4)=14} (2, 5, \underline{8}, 13)\\
&\xrightarrow{s_2=8+2(4-3)=10} (\underline{2}, 5, 11)\\
&\xrightarrow{s_1=2+2(3-1)=6} (3, 9).
\end{align*}
Hence $\Theta(\la)=(\mu^{\o},\mu^{\e})$ with $\mu^{\o}=(3,9)\in\cO_4$ and $\mu^{\e}=(6,10,14)\in\cE_4$ (note that $s_1=6=2\ell(\mu^{\o})+2$, and $|\mu^{\o}|+|\mu^{\e}|=12+30=42$).

Conversely, to compute $\Theta^{-1}((3,9),(6,10,14))$, we start from $\gamma^{(0)}=(3,9)$ and insert $s_1=6$, $s_2=10$, $s_3=14$ in order using the unique boundary condition $u^{(r-1)}_{p_r-1}\le s_r-3$ and $u^{(r-1)}_{p_r}\ge s_r-1$:
\begin{itemize}
\item $u^{(0)}=(5,9)$: for $s_1=6$, $u^{(0)}_0=-\infty\le 3$ and $u^{(0)}_1=5\ge 5$ give $p_1=1$, yielding $\gamma^{(1)}=(2,5,11)$ with $u^{(1)}=(6,7,11)$;
\item $u^{(1)}=(6,7,11)$: for $s_2=10$, $u^{(1)}_2=7\le 7$ and $u^{(1)}_3=11\ge 9$ give $p_2=3$, yielding $\gamma^{(2)}=(2,5,8,13)$ with $u^{(2)}=(8,9,10,13)$;
\item $u^{(2)}=(8,9,10,13)$: for $s_3=14$, $u^{(2)}_3=10\le 11$ and $u^{(2)}_4=13\ge 13$ give $p_3=4$, yielding $\gamma^{(3)}=(2,5,8,12,15)=\la$.
\end{itemize}
\end{example}

\begin{table}[htbp]
  \centering
  \begin{tabular}{c|c|c|c|c}
    $\la\in \cR(16)$ & $\beta(\la)=(\pi;\sigma)$ & $\Theta(\sigma)\in\cO_4\times\cE_4$ & $\ots(\la)$ & $\ets(\la)$\\
    \hline
    $16$ & $(\ep;\, 16)$ & $(\ep, 16)$ & $0$ & $1$\\
    $1+15$ & $(\ep;\, 1+15)$ & $(1+15, \ep)$ & $2$ & $0$\\
    $2+14$ & $(\ep;\, 2+14)$ & $(\ep, 2+14)$ & $0$ & $2$\\
    $3+13$ & $(\ep;\, 3+13)$ & $(3+13, \ep)$ & $2$ & $0$\\
    $4+12$ & $(\ep;\, 4+12)$ & $(\ep, 4+12)$ & $0$ & $2$\\
    $5+11$ & $(\ep;\, 5+11)$ & $(5+11, \ep)$ & $2$ & $0$\\
    $6+10$ & $(\ep;\, 6+10)$ & $(\ep, 6+10)$ & $0$ & $2$\\
    $7+9$ & $([7,9];\, \ep)$ & $(\ep, \ep)$ & $0$ & $0$\\
    $1+3+12$ & $([1,3];\, 12)$ & $(\ep, 12)$ & $0$ & $1$\\
    $1+4+11$ & $(\ep;\, 1+4+11)$ & $(1+9, 6)$ & $2$ & $1$\\
    $1+5+10$ & $(\ep;\, 1+5+10)$ & $(1+5, 10)$ & $2$ & $1$\\
    $1+6+9$ & $(\ep;\, 1+6+9)$ & $(1+7, 8)$ & $2$ & $1$\\
    $2+4+10$ & $([2,4];\, 10)$ & $(\ep, 10)$ & $0$ & $1$\\
    $2+5+9$ & $(\ep;\, 2+5+9)$ & $(3+7, 6)$ & $2$ & $1$\\
    $2+6+8$ & $([4,6];\, 6)$ & $(\ep, 6)$ & $0$ & $1$\\
    $3+5+8$ & $([3,5];\, 8)$ & $(\ep, 8)$ & $0$ & $1$\\
    $1+3+5+7$ & $([1,3]+[5,7];\, \ep)$ & $(\ep, \ep)$ & $0$ & $0$\\
  \end{tabular}
  \vspace{8pt}
  \caption{The partitions $\la\in\cR(16)$ with their pair-singleton decompositions $\beta(\la)=(\pi;\sigma)$, images $\Theta(\sigma)\in\cO_4\times\cE_4$, and statistics $\ots(\la)$ and $\ets(\la)$.}
  \label{tab:R16-Theta}
\end{table}

Finally, we come to the proof of Theorem~\ref{thm:43}. We still follow the ``base partition and increments'' framework. Rewriting the exponent of $q$ in the summand of \eqref{eq:triple-122} as
\[
    2i^2+6j^2+4k^2+6ij+4ik+8jk-i-j = 4k^2+\bigl(8kj+j(6j-1)\bigr)+\bigl(i(4k+6j)+i(2i-1)\bigr),
\]
we recognize it as the weight of the partition
\begin{align*}
    \xi:=\xi(i,j,k):=&[1,3]+[5,7]+\cdots+[4k-3,4k-1]\\
    &+[4k+1,4k+4]+[4k+7,4k+10]+\cdots+[4k+6j-5,4k+6j-2]\\
    &+(4k+6j+1)+(4k+6j+5)+\cdots+(4k+6j+4i-3),
\end{align*}
which consists of $k$ $2$-pairs (parts differing by $2$), $j$ $3$-pairs (parts differing by $3$), and $i$ singletons, and satisfies $\ell(\xi)=i+2j+2k$.

To characterize $\xi(i,j,k)$ as a base partition, we refine $\cR_2$ hierarchically. Let $\varphi_d:\cT_d(i,j)\to\cR_d(i,j)$ denote the weight-preserving bijection constructed in the proof of Theorem~\ref{thm:1}. For any partition $\la\in\cR_2$ with $k$ $2$-pairs, applying Rule~2 ($d=2$) to move all $k$ $2$-pairs backward to $[1,3],\ldots,[4k-3,4k-1]$ yields a partition of the form
\[
    [1,3]+[5,7]+\cdots+[4k-3,4k-1]+\sigma,
\]
where the remaining singletons form a partition $\sigma\in\cR_3$ with smallest part $\ge 4k+1$. By Proposition~\ref{prop:R_d equiv} (with $d=3$), $\sigma$ uniquely decomposes into $j$ $3$-pairs and $i$ singletons for some $i,j\ge 0$, i.e., $\sigma\in\cR_3(i,j)$.

\begin{Def}
For integers $i,j,k\ge 0$, let $\cR_2(i,j,k)$ be the set of partitions $\la\in\cR_2$ having $k$ $2$-pairs whose reduced singleton partition $\sigma$ (after moving all $2$-pairs backward via Rule~2 for $d=2$) belongs to $\cR_3(i,j)$.
\end{Def}

Clearly $\cR_2=\bigsqcup_{i,j,k\ge 0}\cR_2(i,j,k)$, and every $\la\in\cR_2(i,j,k)$ satisfies $\ell(\la)=i+2j+2k$ and $\sol_2(\la)=i+2j$.

\begin{lemma}\label{lem:xi}
The partition $\xi:=\xi(i,j,k)$ as defined above is the unique base partition in $\cR_2(i,j,k)$.
\end{lemma}

\begin{proof}
Let $\la\in\cR_2(i,j,k)$. Applying Rule~2 ($d=2$) to move all $k$ $2$-pairs of $\la$ backward to $[1,3],\ldots,[4k-3,4k-1]$ yields $\tilde{\la}:=[1,3]+\cdots+[4k-3,4k-1]+\sigma$ with $\sigma\in\cR_3(i,j)$ and smallest part $\ge 4k+1$. Since each backward move decreases the weight by $2$, we have $|\la|\ge |\tilde{\la}|$, with equality holding if and only if no backward move is performed (i.e., the $k$ $2$-pairs of $\la$ already occupy $[1,3],\ldots,[4k-3,4k-1]$).

Next, subtracting $4k$ from each of the $i+2j$ parts of $\sigma$ yields a partition $\sigma'\in\cR_3(i,j)$ satisfying $|\sigma|=|\sigma'|+4k(i+2j)$. By Lemma~\ref{lem:beta} (with $d=3$), we have $|\sigma'|\ge |\beta_3(i,j)|$, with equality holding if and only if $\sigma'=\beta_3(i,j)$. Consequently,
\[
    |\la|\ge |\tilde{\la}| = 4k^2 + 4k(i+2j) + |\sigma'| \ge 4k^2 + 4k(i+2j) + |\beta_3(i,j)| = |\xi|,
\]
and equality holds if and only if $\la=\tilde{\la}$ and $\sigma'=\beta_3(i,j)$, that is, $\la=\xi$.
\end{proof}

For $i,j,k\ge 0$, introduce the set of partition quadruples
\[
    \cT(i,j,k):=\{(\xi,\mu,\eta^{(3)},\eta^{(2)}): \mu\in\cP_i,\;\eta^{(3)}\in 2\cP_j,\;\eta^{(2)}\in 2\cP_k\},
    \qquad \cT:=\bigcup_{i,j,k\ge 0}\cT(i,j,k),
\]
with weight $|(\xi,\mu,\eta^{(3)},\eta^{(2)})|:=|\xi|+|\mu|+|\eta^{(3)}|+|\eta^{(2)}|$.

\begin{proof}[Proof of Theorem~\ref{thm:43}]
By \eqref{gf:Pm}, \eqref{gf:Em}, and the weight of $\xi=\xi(i,j,k)$, the generating function of $\cT(i,j,k)$ is
\[
    \sum_{(\xi,\mu,\eta^{(3)},\eta^{(2)})\in\cT(i,j,k)} q^{|(\xi,\mu,\eta^{(3)},\eta^{(2)})|}
    = \frac{q^{2i^2+6j^2+4k^2+6ij+4ik+8jk-i-j}}{(q;q)_i(q^2;q^2)_j(q^2;q^2)_k},
\]
which matches the $(i,j,k)$-summand of \eqref{eq:triple-122}. It therefore suffices to construct a weight- and length-preserving bijection $\tilde{\varphi}:\cT(i,j,k)\to\cR_2(i,j,k)$ by composing $\varphi_3$ and $\varphi_2$ from Theorem~\ref{thm:1}.

\medskip
\noindent\textbf{From $\cT(i,j,k)$ to $\cR_2(i,j,k)$.}
Given $(\xi,\mu,\eta^{(3)},\eta^{(2)})\in\cT(i,j,k)$, we construct $\la:=\tilde{\varphi}(\xi,\mu,\eta^{(3)},\eta^{(2)})$ in two steps:
\begin{enumerate}[(1)]
\item \emph{Build the reduced singleton partition $\sigma\in\cR_3(i,j)$.} Apply $\varphi_3$ to $(\beta_3(i,j),\mu,\eta^{(3)})\in\cT_3(i,j)$ to obtain $\sigma':=\varphi_3(\beta_3(i,j),\mu,\eta^{(3)})\in\cR_3(i,j)$, and add $4k$ to each of its $i+2j$ parts to get $\sigma=(\sigma_1,\ldots,\sigma_{i+2j})\in\cR_3(i,j)$ with $\sigma_1\ge 4k+1$. (Equivalently, keep the $k$ $2$-pairs of $\xi$ fixed and apply the forward moves of Theorem~\ref{thm:1} for $d=3$ to its $3$-pairs and singletons using $\mu$ and $\eta^{(3)}$.) Note that
\[
    |\sigma| = |\sigma'|+4k(i+2j) = |\beta_3(i,j)|+4k(i+2j)+|\mu|+|\eta^{(3)}|.
\]
\item \emph{Move the $k$ $2$-pairs using $\varphi_2$.} Since $\sigma\in\cR_3$ has length $i+2j$ and smallest part $\ge 4k+1$, its parts satisfy $\sigma_r\ge 4k+3r-2$ for $1\le r\le i+2j$, and setting $\nu_r:=\sigma_r-(4k+3r-2)$ defines a partition $\nu=(\nu_1,\ldots,\nu_{i+2j})\in\cP_{i+2j}$ (as $\nu_{r+1}-\nu_r=(\sigma_{r+1}-\sigma_r)-3\ge 0$). Adding $\nu_r$ to the $r$-th singleton of $\beta_2(i+2j,k)$ yields $[1,3]+\cdots+[4k-3,4k-1]+\sigma$. Now set
\[
    \la := \varphi_2\bigl(\beta_2(i+2j,k),\nu,\eta^{(2)}\bigr) \in \cR_2(i+2j,k),
\]
which simply treats all $i+2j$ parts of $\sigma$ as $\cR_2$-singletons and moves the $k$ $2$-pairs forward according to $\eta^{(2)}\in 2\cP_k$ via Rule~1 ($d=2$).
\end{enumerate}
By construction, moving all $k$ $2$-pairs of $\la$ backward via Rule~2 ($d=2$) recovers $\sigma\in\cR_3(i,j)$, so $\la\in\cR_2(i,j,k)$. Moreover, $\ell(\la)=i+2j+2k$, $\sol_2(\la)=i+2j$, and
\[
    |\la| = |\beta_2(i+2j,k)|+|\nu|+|\eta^{(2)}| = 4k^2+|\sigma|+|\eta^{(2)}| = |\xi|+|\mu|+|\eta^{(3)}|+|\eta^{(2)}|.
\]

\medskip
\noindent\textbf{From $\cR_2(i,j,k)$ to $\cT(i,j,k)$.}
Conversely, given $\la\in\cR_2(i,j,k)$, we invert $\tilde{\varphi}$ in two steps:
\begin{enumerate}[(1)]
\item Apply $\varphi_2^{-1}$ to $\la\in\cR_2(i+2j,k)$ to obtain $(\beta_2(i+2j,k),\nu,\eta^{(2)})\in\cT_2(i+2j,k)$, where $\eta^{(2)}\in 2\cP_k$ and adding $\nu$ to the singletons of $\beta_2(i+2j,k)$ gives the reduced singleton partition $\sigma\in\cR_3(i,j)$ with $\sigma_1\ge 4k+1$.
\item Subtract $4k$ from each part of $\sigma$ to get $\sigma'\in\cR_3(i,j)$, and apply $\varphi_3^{-1}$ to obtain $(\beta_3(i,j),\mu,\eta^{(3)}):=\varphi_3^{-1}(\sigma')\in\cT_3(i,j)$. Set $\tilde{\varphi}^{-1}(\la):=(\xi(i,j,k),\mu,\eta^{(3)},\eta^{(2)})\in\cT(i,j,k)$.
\end{enumerate}

Since adding $4k$ to every part is a bijection between $\cR_3(i,j)$ and partitions in $\cR_3(i,j)$ with smallest part $\ge 4k+1$, and both $\varphi_3$ and $\varphi_2$ are bijections by Theorem~\ref{thm:1}, $\tilde{\varphi}$ and $\tilde{\varphi}^{-1}$ are mutual inverses. Summing over all $i,j,k\ge 0$ completes the proof of Theorem~\ref{thm:43}.
\end{proof}

\begin{example}
Take $(i,j,k)=(1,1,1)$, for which the base partition is $\xi=\xi(1,1,1)=[1,3]+[5,8]+(11)$ of weight $28$, and consider the quadruple $(\xi,\mu,\eta^{(3)},\eta^{(2)})=(\xi,(0),(2),(6))\in\cT(1,1,1)$ of total weight $36$.

To compute $\tilde{\varphi}(\xi,(0),(2),(6))$:
\begin{enumerate}[(1)]
\item \emph{Build $\sigma\in\cR_3(1,1)$ via $\varphi_3$.} Starting from $\beta_3(1,1)=[1,4]+(7)$, since $\mu=(0)$ the singleton $(7)$ is unchanged, and applying $\eta^{(3)}_1/2=1$ forward move to $[1,4]$ via Rule~1 ($d=3$) gives
\[
    \mathbf{[1,4]}+(7)
    \xrightarrow{\text{forward}} \mathbf{[2,5]}+(7)
    \xrightarrow{\text{adjustment}} (1)+\mathbf{[5,8]},
\]
so $\sigma'=\varphi_3(\beta_3(1,1),(0),(2))=(1)+[5,8]\in\cR_3(1,1)$. Adding $4k=4$ to each of its three parts yields $\sigma=(5,9,12)\in\cR_3(1,1)$.

\item \emph{Move the $2$-pair via $\varphi_2$.} Comparing $\sigma=(5,9,12)$ with the singletons $(5,8,11)$ of $\beta_2(3,1)=[1,3]+(5)+(8)+(11)$ gives $\nu=(0,1,1)\in\cP_3$. Treating all parts of $\sigma$ as $\cR_2$-singletons, we apply $\eta^{(2)}_1/2=3$ forward moves to $[1,3]$ via Rule~1 ($d=2$):
\begin{align*}
    \mathbf{[1,3]}+(5)+(9)+(12)
    &\xrightarrow{\text{Rule~1}} (1)+\mathbf{[4,6]}+(9)+(12)
    \xrightarrow{\text{forward}} (1)+\mathbf{[5,7]}+(9)+(12)\\
    &\xrightarrow{\text{Rule~1}} (1)+(5)+\mathbf{[8,10]}+(12).
\end{align*}
\end{enumerate}
Hence $\tilde{\varphi}(\xi,(0),(2),(6))=\la=(1)+(5)+[8,10]+(12)=1+5+8+10+12\in\cR_2(1,1,1)$.

Conversely, to compute $\tilde{\varphi}^{-1}(\la)$:
\begin{enumerate}[(1)]
\item Applying $\varphi_2^{-1}$ moves $[8,10]$ backward three times via Rule~2 ($d=2$):
\begin{align*}
    (1)+(5)+\mathbf{[8,10]}+(12)
    &\xrightarrow{\text{Rule~2}} (1)+\mathbf{[5,7]}+(9)+(12)
    \xrightarrow{\text{backward}} (1)+\mathbf{[4,6]}+(9)+(12)\\
    &\xrightarrow{\text{Rule~2}} \mathbf{[1,3]}+(5)+(9)+(12),
\end{align*}
recording $\eta^{(2)}=(6)$ and recovering the reduced singleton partition $\sigma=5+9+12\in\cR_3(1,1)$.

\item Subtracting $4k=4$ from each part of $\sigma$ gives $\sigma'=(1)+[5,8]\in\cR_3(1,1)$. Applying $\varphi_3^{-1}$ (one backward move via Rule~2 for $d=3$) reduces $\sigma'$ to $\beta_3(1,1)=[1,4]+(7)$, recording $\eta^{(3)}=(2)$ and $\mu=(0)$, and recovering $(\xi(1,1,1),(0),(2),(6))$.
\end{enumerate}
\end{example}

\section{Conclusion}\label{sec:con}
We generalized $\sol$ to $\sol_d$ on $\cR_d$ via base partitions, and gave combinatorial proofs of several double and triple sum Rogers--Ramanujan type identities for $\cR=\cR_2$ using sign-reversing involutions and $(\ots,\ets)$.
These bijections provide combinatorial interpretations for recent $q$-series identities from Bailey transforms and Nahm's problem.
A natural future direction is to extend this framework to Andrews--Gordon partitions and higher-rank Nahm sums.

\section*{Acknowledgement} 
Shishuo Fu was supported by the National Natural Science Foundation of China (grant no. 12671383) and the Fundamental Research Funds for the Central Universities (grant no.~2025CDJ-IAISYB-008).


\end{document}